\documentclass[a4paper]{amsart}
\usepackage[T1]{fontenc}
\usepackage{lmodern}
\usepackage{amssymb}
\usepackage{xcolor}
\usepackage{graphicx} 
\usepackage[hidelinks]{hyperref}
\usepackage{thmtools}
\usepackage{eucal}

\numberwithin{equation}{section}
\newtheorem{theorem}{Theorem}[section]
\newtheorem{lemma}[theorem]{Lemma}
\newtheorem{corollary}[theorem]{Corollary}
\theoremstyle{definition}
\declaretheorem[name=Assumption, qed=\qedsymbol]{assumption}
\theoremstyle{remark}
\newtheorem{example}[theorem]{Example}
\newtheorem{remark}[theorem]{Remark}

\renewcommand{\ker}{\mathcal{N}}
\newcommand{\R}{\mathbb R}
\newcommand{\Sym}{\mathbb S}
\newcommand{\Xsp}{X}
\newcommand{\Ysp}{Y}
\newcommand{\Pp}[1]{\mathbb P_{#1}}
\newcommand{\Th}{\mathcal T}
\newcommand{\Vh}{\mathcal V}
\newcommand{\Eh}{\mathcal E}
\newcommand{\Hess}{\nabla^2}
\newcommand{\dD}{\operatorname{divDiv}}
\newcommand{\Div}{\operatorname{Div}}
\newcommand{\divv}{\operatorname{div}}
\newcommand{\curl}{\operatorname{curl}}
\newcommand{\eps}{\varepsilon}
\newcommand{\RM}{\mathrm{RM}}
\newcommand{\tr}{\operatorname{tr}}
\newcommand{\norm}[1]{\lVert#1\rVert}
\newcommand{\jump}[1]{[\![#1]\!]}
\newcommand{\supp}{\operatorname{supp}}
\newcommand{\osc}{\operatorname{osc}}
\newcommand{\argmin}{\operatorname*{arg\,min}}

\title[Kernel-compatible equilibrated error estimators]
      {Kernel-compatible localization of equilibrated error estimators}
\date{}

\begin{document}
	
\author{Dietmar Gallistl}
\thanks{D.~Gallistl is supported by the European Research Council
	(StG \emph{DAFNE}, ID 891734).}
\address[Dietmar Gallistl]{Institut f\"ur Mathematik, Universit\"at Jena, 07743 Jena, Germany}
\email{dietmar.gallistl [at] uni-jena.de}

\author{Yuwen Li}
\thanks{Y.~Li is supported by the National Natural Science Foundation of China under grant number 12471346.}
\address[Yuwen Li]{School of Mathematical Sciences, Zhejiang University, Hangzhou, People's Republic of China}
\email{liyuwen@zju.edu.cn}

\author{Zhen Liu}
\thanks{Z.~Liu is supported by the Sino-German (CSC-DAAD) Postdoc Scholarship Program, ID 202406010516.}
\address[Zhen Liu]{Institut f\"ur Mathematik, Universit\"at Jena, 07743 Jena, Germany}
\email{z.liu [at] uni-jena.de}

	\begin{abstract}
	 A localization principle for equilibrated-flux based 
	 a~posteriori error estimators is devised which is compatible
	 with the kernel of the involved differential operator.
	 While in standard second-order elliptic problems the kernel
	 of the gradient is given by the constants, which conform to
	 the gradients of the usual partition of unity defined by
	 finite element hat functions, the localization problems with
	 a richer kernel, such as higher-order elliptic operators,
	 elasticity, or Maxwell's operator, require further compatibility
	 in the design of an equilibrated flux.
	 A local correction procedure is presented under abstract
	 assumptions and worked out in detail for the biharmonic equation
	 and stationary Maxwell's equations as the principal examples.
	\end{abstract}
	
	\maketitle

\section{Introduction}

A~posteriori error estimation via equilibrated fluxes has reached
a considerable stage of maturity for second-order elliptic partial
differential equations (PDEs).
Their main attraction is a constant-free and therefore guaranteed
reliability bound for the discretization error of the finite element
method (FEM).
The basic principle behind this methodology is the
Prager--Synge or hypercircle identity
\cite{PragerSynge1947}.
For an overview we refer to
\cite{DestuynderMetivier1999,
      Braess2007,
      BraessPillweinSchoeberl2009,
      ErnVohralik2015,
      CFV2026,AR2011}
and the references therein.
Importantly, an equilibrated flux can be constructed without the
need of solving a global linear system when the equilibration
process is localized through a partition-of-unity approach.
Considering the standard nodal hat basis of lowest-order
finite element functions, denoted by $\psi_a$ in what follows,
where $a$ refers to a vertex in the mesh so that $\psi_a$
is supported on the vertex patch $\omega_a$,
the global residual $R$ is then localized as follows
$R_a(\cdot) := R(\psi_a \cdot)$.
Obtaining a discrete lifting of such a local residual
as a vector field requires solving a local linear system.
For this to be well-posed, the local residual must be
kernel-compatible, that is, $R_a(p)=0$  for all $p$
in the kernel of the differential operator over the
local space.
In the case of the Laplacian, the kernel is spanned by 
the constants, so that $\psi_a$ and $p\psi_a$ belong
to the same space, and kernel compatibility follows from
Galerkin orthogonality.

For more general problems such as the biharmonic equation,
this is no longer true.
As an example, in the case of clamped boundary conditions over
a suitable domain $\Omega$, we mention the standard quintic 
$H^2_0(\Omega)$-conforming Argyris approximation.
Localization of the residual, which is then an element in
the Sobolev space $H^{-2}(\Omega)$, requires an 
$H^2(\Omega)$-conforming partition of unity.
The involved functions cannot be piecewise affine, and
a simple choice of $\psi_a$ as the nodal-degree-of-freedom
Argyris basis function results in piecewise quintic $\psi_a$.
But the kernel of the relevant differential operator,
which now is the Hessian, equals the space of affine functions.
The product $p\psi_a$ of such affine $p$ with the 
partition-of-unity function will thus in general have
polynomial degree strictly larger than five and, in the
absence of Galerkin orthogonality, it will violate the
kernel compatibility, so that the local problem may
be unsolvable.

In this paper, we propose a mechanism to recover the
kernel compatibility by a rather general correction procedure,
which in the case of the Laplacian results in a trivial zero
correction and as such is consistent with the properties described
above.
The basic idea, in the example of the biharmonic operator,
is to consider the elementwise residual and to subtract
from $R(\psi_a\cdot)$ a suitable correction, represented
by a density $\rho_a$, which recovers the kernel compatibility.
We work out this idea in a general setting described in
Section~\ref{sec:framework} below.
This setting does not require the kernel to be finite-dimensional.
As an illustration we give details on the concrete design
of the equilibrated field for the biharmonic equation
(finite-dimensional kernel) and the curl-curl problem
(infinite-dimensional kernel) as the principal
applications.
In the latter we reduce the infinite-dimensional kernel
on a vertex patch to a finite-dimensional kernel on
an edge patch by resorting to the de~Rham complex.
We assess the quality of the proposed error estimators
in some numerical experiments for the two model problems. 

Existing works on equilibrated error estimators for
the biharmonic equation are based on a
Hellan--Herrmann--Johnson equilibration for
certain discontinuous Galerkin methods
\cite{BraessHoppeLinsenmann2018, BPS2020, Li2025, Gedicke2026}.
To our knowledge,
the only work on equilibration for conforming FEM of biharmonic equations
is \cite{DingLi2026}, where the problem of kernel compatibility
does not arise because high-order discretizations are
considered.
As for the curl-curl problem, we
mention the work \cite{BraessSchoeberl2008} for lowest-order edge elements,
\cite{GGP2020}
and its $p$-robust version ~\cite{GGPS2021}.
The problem of kernel compatibility for the curl-curl
problem was already solved by \cite{CFV2023},
and our framework offers an alternative approach
that generalizes to other problems as well.
For further results on equilibrated fluxes in the context
of the curl operator, we refer to
\cite{CFEV2021,CF2023}.

The remaining parts of this paper are organized as follows.
Section~\ref{sec:framework} develops the abstract framework
of kernel-compatible residual localization,
discusses data oscillation and provides a conservative degree reduction.
Section~\ref{sec:finite-dim} applies the framework to the quintic 
Argyris discretization of the biharmonic equation and 
gives a remark on the extension to linear elasticity.
Section~\ref{sec:curlcurl} treats the three-dimensional curl-curl problem by
edge-patch kernel corrections and vertex-patch curl liftings.
	
Throughout this work,
the notation $A\lesssim B$ means $A\le CB$, where $C$ is independent 
of the mesh size. Dependence on fixed polynomial degrees
or shape regularity of the mesh as well as ellipticity bounds
is possible.

\section{Framework of Equilibrated Flux}\label{sec:framework}
	
	We present a unified framework for constructing an equilibrated estimator for various differential equations with conforming discretizations.  The kernel compatibility condition is crucial for the solvability of the local lifting problems on vertex patches, and we restore it through a conservative additive residual correction.
	
	\subsection{Setting}\label{subsec:abstract-settings}
	Let $\Omega\subset\R^d$ ($d\in\{2,3\}$)  be a bounded, open, connected polytopal Lipschitz domain with boundary $\partial \Omega$.  Let $\Xsp$ and $\Ysp$ be finite-dimensional inner-product spaces (specifically $\R$, $\R^d$, or the space $\Sym$ of symmetric $d\times d$ matrices). For an open set $G\subset\Omega$, let $L^2(G;\Xsp)$ and $H^s(G;\Xsp)$ denote the usual Lebesgue and Sobolev spaces with norm $\norm\cdot_{s,G}$; we omit the target space for scalar functions and write $\norm\cdot_G=\norm\cdot_{0,G}$ and $(\cdot,\cdot)_G$ for the $L^2$ norm and inner product on $G$. The space $H_0^s(G;\Xsp)$ is the closure of $C_0^\infty(G;\Xsp)$ in $H^s(G;\Xsp)$. 
	
Let $D$ be a linear differential operator of order $m\ge1$ from $\Xsp$-valued to $\Ysp$-valued functions. We impose homogeneous essential boundary conditions by taking $V$ to be the closure of $C_0^\infty(\Omega;\Xsp)$ in the graph norm $(\norm{v}_\Omega^2+\norm{Dv}_\Omega^2)^{1/2}$.
	Denote the global continuous kernel by $\ker:=\operatorname{ker}(D|_V)=\{v\in V:Dv=0\}$, and its $L^2$-orthogonal complement in $L^2(\Omega;X)$ by $\ker^\perp:=\{v\in L^2(\Omega;X):(v,w)_\Omega=0\text{ for all }w\in\ker \}$. 
	Let $\mathcal A\in L^\infty(\Omega;\mathcal L(\Ysp,\Ysp))$ be a symmetric,  bounded, and uniformly positive-definite constitutive tensor satisfying
	\begin{equation}
	\label{eq:mathcalA}
	\alpha_*\norm\tau_\Omega^2\le(\mathcal A\tau,\tau)_\Omega\le\alpha^*\norm\tau_\Omega^2
	\qquad\text{for all }\tau\in L^2(\Omega;\Ysp),
	\end{equation}
	with constants $0<\alpha_*\le\alpha^*<\infty$, and define $|v|_{\mathcal A,G}:=\norm{\mathcal A^{1/2}Dv}_G$ on open sets $G\subset\Omega$.
	Given $f\in L^2(\Omega;\Xsp) \cap\ker^\perp$, the continuous problem seeks $u\in V$ such that
	\begin{equation}\label{eq:continuous}
		(\mathcal A Du,Dv)_\Omega=(f,v)_\Omega
		\qquad\text{for all }v\in V.
	\end{equation}
	We assume the global Poincar\'e inequality $\norm v_\Omega\lesssim\norm{Dv}_\Omega$ for all  $v \in V\cap \ker^\perp$. 
	This and~\eqref{eq:mathcalA} imply that $|\cdot|_{\mathcal A,\Omega}$ is a norm on $V \cap \ker^\perp$. Since $\mathcal{N}$ is closed in $L^2(\Omega;X)$ and $f\in\mathcal{N}^\perp$,
	it suffices to test~\eqref{eq:continuous} with $v\in V\cap\mathcal{N}^\perp$. The Lax--Milgram lemma on $V\cap\mathcal{N}^\perp$ therefore shows that~\eqref{eq:continuous} admits a unique solution $u\in V \cap \ker^\perp$.
	
	Let $\Th$ be a conforming mesh of $\Omega$ from a shape-regular
	family
	and let $S_h$ be a conforming finite element space on $\Th$ without boundary conditions. Define the conforming discrete space $V_h:=S_h\cap V$ with discrete kernel $\ker_h:=V_h\cap\ker$ and 
	$L^2$-orthogonal complement $\ker_h^\perp \subseteq L^2(\Omega;X)$.
	Its Galerkin approximation $u_h\in V_h$ satisfies
	\begin{equation}
		\label{eq:discrete}
		(\mathcal A Du_h,Dv_h)_\Omega=(f,v_h)_\Omega
		\qquad\text{for all }v_h\in V_h.
	\end{equation}
	The compatibility condition $f\in\ker^\perp$ ensures a unique solution $u_h\in V_h\cap\ker_h^\perp$.
	Define the global residual $R \in V^\prime$ by 
	\begin{equation}\label{eq:global-residual}
		R(v):=(f,v)_\Omega-(\mathcal A Du_h,Dv)_\Omega
		=(\mathcal A D(u-u_h),Dv)_\Omega \quad  \text{ for all } v \in V.
	\end{equation}
Then $R|_{\ker}=0$ and~\eqref{eq:discrete} gives the Galerkin 
orthogonality $R|_{V_h}=0$.
We measure $R$ in the dual norm induced by the seminorm
$|\cdot|_{\mathcal A,\Omega}$ and observe
	\begin{equation}\label{eq:residual-norm}
		\norm R_{V'}:=\sup_{v\in V,\ |v|_{\mathcal A,\Omega}>0}
		\frac{|R(v)|}{|v|_{\mathcal A,\Omega}}
		=|u-u_h|_{\mathcal A,\Omega}.
	\end{equation}
Thus, estimating the energy error $|u-u_h|_{\mathcal A,\Omega}$ 
is equivalent to bounding $\norm R_{V'}$.
	
	\subsection{Meshes and discrete functions}
        \label{sec:meshes}
For each element $T\in\Th$ and $(d-1)$-dimensional facet $F$, 
let $h_T:=\operatorname{diam}(T)$ and $h_F:=\operatorname{diam}(F)$. 
For $\ell\ge0$ and an open set $G$, let $\Pp\ell(G)$ denote 
polynomial functions on $G$ of total degree at most $\ell$, with 
vector- or tensor-valued spaces $\Pp\ell(G;\Xsp)$ and $\Pp\ell(G;\Ysp)$; let $\Pi_\ell^T$ and $\Pi_\ell^F$ denote the $L^2$-orthogonal projectors onto $\Pp\ell$ on $T$ and $F$. Introduce the Raviart--Thomas spaces with $\ell\ge0$ and N\'ed\'elec spaces with $\ell\ge1$ (for $d=3$) on $T\in\Th$ as
	\begin{equation*}
		\begin{aligned}
			\mathrm{RT}_\ell(T) :=\Pp\ell(T;\R^d)+x\Pp\ell(T),  \, \,
			\mathrm{ND}_\ell(T) :=\Pp{\ell-1}(T;\R^3)+x\times\Pp{\ell-1}(T;\R^3).
		\end{aligned}
	\end{equation*}
	For any submesh $\mathcal M\subset\Th$ with domain $\Omega_{\mathcal M}:=\operatorname{int}\bigcup_{T\in\mathcal M}\overline T$, define the broken polynomial space $\Pp\ell(\mathcal M):=\bigl\{v\in L^2(\Omega_{\mathcal M}):v|_T\in\Pp\ell(T)\text{ for all }T\in\mathcal M\bigr\}$,
	and analogously $\Pp\ell(\mathcal M;\Xsp)$, $\Pp\ell(\mathcal M;\Ysp)$, $\mathrm{RT}_\ell(\mathcal M)$ and $\mathrm{ND}_\ell(\mathcal M)$.

	Let $\Vh$ be the set of vertices of $\Th$, partitioned into interior vertices $\Vh^{\rm i}$ and boundary vertices $\Vh^\partial:=\Vh\setminus\Vh^{\rm i}$. Let $\Eh$ be the set of $(d-1)$-dimensional facets of $\Th$, partitioned into interior facets $\Eh^{\rm i}$ and boundary facets $\Eh^\partial:=\Eh\setminus\Eh^{\rm i}$. For each $T\in\Th$, let $\mathcal V(T)$ and $\mathcal E(T)$ denote its vertices and facets, respectively. On each interior facet $F\in\Eh^{\rm i}$ shared by $T^+,T^-\in\Th$, fix a unit normal $n_F$ pointing from $T^+$ to $T^-$ and define the jump
	$\jump{w}_F:=w|_{T^+}-w|_{T^-}$. For $a\in\Vh$, define the element patch, its open domain, and its diameter by
	\[
	\mathcal T_a:=\{T\in\Th:a\in\mathcal V(T)\},\qquad
	\omega_a:=\operatorname{int}\bigcup_{T\in\mathcal T_a}\overline T,
	\qquad h_a:=\operatorname{diam}(\omega_a).
	\]
	For the local mesh $\mathcal T_a$ on $\omega_a$, let $\mathcal V_a$ be the set of vertices of $\mathcal T_a$, $\mathcal V_a^\partial := \mathcal V_a \setminus \{a\}$ the set of vertices neighboring $a$, and $\mathcal E_a = \mathcal E_a^{\rm i}\cup\mathcal E_a^\partial$ the facets of $\mathcal T_a$ partitioned into interior facets $\mathcal E_a^{\rm i}$ of $\omega_a$ and patch-boundary facets $\mathcal E_a^\partial$ on $\partial\omega_a$.
	Let $N_{\rm ov}:=\max_{T\in\Th}\#\mathcal V(T)$ denote the overlap number.
	The shape regularity implies that
	$N_{\rm ov}$ is uniformly bounded and that
	$h_T \eqsim h_a$ for all $T\in\mathcal T_a$.
	
    Given $a \in \Vh$, the boundary of the vertex patch $\partial \omega_a$ is divided into two parts $\partial \omega_a = \overline{\Gamma_a^D} \cup \overline{\Gamma_a^0}$, where $\Gamma_a^D$ is the union of the physical boundary facets in $\partial \omega_a \cap \partial \Omega$ containing $a$ ($\Gamma_a^D=\emptyset$ for an interior vertex $a \in \Vh^{\rm i}$), and $\Gamma_a^0 := \partial\omega_a\setminus\overline{\Gamma_a^D}$.
    Let $\mathcal E_a^0$ denote the facets of $\mathcal E_a^\partial$ on $\Gamma_a^0$.
For each $a\in\Vh$, let $V_a$ be a Hilbert space of functions
$v\in L^2(\omega_a;X)$ with $Dv\in L^2(\omega_a;Y)$, equipped with the graph
norm, that satisfies the homogeneous essential boundary conditions of $V$ on
$\Gamma_a^D$. It is specified for
each model below, and we note that $v|_{\omega_a}\in V_a$ for all
$v\in V$. Define the local patch kernel
	\[
	\ker_a :=\operatorname{ker} (D|_{V_a}) =\{p\in V_a:Dp=0\}.
	\]
	
\begin{remark}[Laplace equation]\label{rem:laplace}
	For the Laplace equation $-\Delta u=f$ with homogeneous Dirichlet boundary conditions, we take $\Xsp=\R$, $\Ysp=\R^d$, $D=\nabla$ ($m=1$), $\mathcal A=\mathcal I$, and $V=H_0^1(\Omega)$. Then $V_a=\{v\in H^1(\omega_a):v=0\text{ on }\Gamma_a^D\}$ for every $a\in\Vh$. For an interior vertex $a\in\Vh^{\rm i}$, we have $\Gamma_a^D=\emptyset$, $V_a=H^1(\omega_a)$, and $\ker_a=\Pp0(\omega_a)$, whereas for a boundary vertex $a\in\Vh^\partial$, we have $\Gamma_a^D\ne\emptyset$ and $\ker_a=\{0\}$.
\end{remark}

	\subsection{Local residual and kernel compatibility}\label{subsec:abstract-local}
Recall that $m$ is the order of the differential operator $D$. We make the following partition-of-unity and local stability assumption.
	
	\begin{assumption}
		\label{ass:partition}
		(i) (partition of unity) There exist piecewise polynomial functions $\psi_a\in W^{m,\infty}(\Omega)$ on $\Th$ such that 
		$$
		\sum_{a\in\Vh}\psi_a=1, \quad \supp\psi_a\subset\overline{\omega_a}, \quad h_a^j\norm{\nabla^j\psi_a}_{L^\infty(\omega_a)}\le C_\psi \text{ for } 0\le j\le m,
		$$
		and the zero extension of $\psi_av$ belongs to $V$ for all $v\in V_a$ and $a \in \Vh$. \\
		(ii) (local stability) Assume that each $v\in V_a$ admits a decomposition $v=v_0+p$ with $v_0\in V_a$ and $p\in\ker_a$ such that
		$$
			h_a^{-m}\norm{v_0}_{\omega_a}\le C_P\norm{Dv}_{\omega_a},
			\qquad
			\norm{D(\psi_av_0)}_{\omega_a}\le C_{\psi,P}\norm{Dv}_{\omega_a}.
		$$
		The constants $C_\psi$, $C_P$ and $C_{\psi,P}$ are independent of the mesh size.
	\end{assumption}
	
	In the following, we always identify $\psi_av$ for $v\in V_a$ with its zero extension in $V$ when evaluating $R(\psi_av)$. For the Laplace equation as in Remark~\ref{rem:laplace}, given a conforming discrete space $V_h\subset V$ and the piecewise linear hat functions $\psi_a$, recall the standard localization $\tilde R_a(v):=R(\psi_av)$ for $v\in V_a$~\cite{BraessPillweinSchoeberl2009,ErnVohralik2015,ErnSmearsVohralik2017}. The partition of unity yields conservation and Galerkin orthogonality yields local kernel compatibility:
	\begin{equation}
	\label{prop}
   \sum_{a\in\Vh}\tilde R_a(v|_{\omega_a})=R(v) \quad \text{ and } \quad \tilde R_a(p) = 0 \text{ for all } p \in \ker_a, a \in \Vh.
	\end{equation}
 However, Galerkin orthogonality does not imply $\tilde R_a(p)=0$
 for $p\in\ker_a$ when $\psi_a\ker_a\not\subset V_h$.
 We will restore kernel compatibility through a correction
by a piecewise polynomial
 density $\rho_a$ whose patchwise sum vanishes and whose local moments match $R(\psi_ap)$ on $\ker_a$.
	
	\begin{assumption}[conservative kernel-compatible correction]\label{ass:correction}
		For every $a\in\Vh$, there exists a piecewise polynomial $\rho_a\in\Pp\ell(\mathcal T_a;\Xsp)$ for some fixed $\ell\ge0$, extended by zero outside $\omega_a$, such that\\
(i) (correction conservation) $\sum_{a\in\Vh}\rho_a=0$ in $\Omega$. \\
(ii) (correction compatibility) $(\rho_a,p)_{\omega_a}=R(\psi_ap)$ for all $p\in\ker_a$.\\
(iii) (correction stability) $h_a^m\norm{\rho_a}_{\omega_a} \le C_\rho|u-u_h|_{\mathcal A,\omega_a}$, \\
with $m$ the order of $D$ and $C_\rho$ a mesh-independent constant.
	\end{assumption}

	Given $a \in \Vh$, define the corrected local residual by
	\begin{equation}\label{def:corrected-residual}
		R_a(v):=R(\psi_av)-(\rho_a,v)_{\omega_a}
		\qquad\text{for all }v\in V_a.
	\end{equation}
	For any functional $\mathcal G \in V_a'$ satisfying $\mathcal G(p) = 0$ for all $p \in \ker_a$, define
	\[
	\norm{\mathcal G}_{D,a}:=
	\sup_{v\in V_a,\ |v|_{\mathcal A,\omega_a}>0}
	\frac{|\mathcal G(v)|}{|v|_{\mathcal A,\omega_a}}.
	\]
    We next show that
	the conditions in Assumption~\ref{ass:correction} restore kernel compatibility and preserve conservation and local stability.
	
	\begin{lemma}[corrected localization]
		\label{lem:correction}
		Under Assumptions~\ref{ass:partition}--\ref{ass:correction}, the functionals $R_a$ in~\eqref{def:corrected-residual} satisfy
		$$
			\sum_{a\in\Vh}R_a(v|_{\omega_a})=R(v)\quad\text{for all }v\in V,\qquad
			R_a(p)=0\quad\text{for all }p\in \ker_a,
			$$
		and $\norm{R_a}_{D,a}\le C_{\rm loc}|u-u_h|_{\mathcal A,\omega_a}$ with $C_{\rm loc}:=(\alpha^*/\alpha_*)^{1/2}C_{\psi,P}+\alpha_*^{-1/2}C_PC_\rho$. Thus, 
		$$
			N_{\rm ov}^{-1/2}\norm R_{V'}
			\le\Bigl(\sum_{a\in\Vh}\norm{R_a}_{D,a}^2\Bigr)^{1/2}
			\le N_{\rm ov}^{1/2}C_{\rm loc}\norm R_{V'}.
			$$
	\end{lemma}
	\begin{proof}
	    We recall from Assumption~\ref{ass:partition}(i)
	    and Assumption~\ref{ass:correction}(i)
	    that the $\psi_a$ sum up to 1 and the $\rho_a$
	    sum up to 0.
	    Thus, summing~\eqref{def:corrected-residual} over $a\in\Vh$
	    yields
		$$
			\sum_{a\in\Vh}R_a(v|_{\omega_a})=R\Bigl(\sum_{a\in\Vh}\psi_av\Bigr)-\Bigl(\sum_{a\in\Vh}\rho_a,v\Bigr)_\Omega=R(v)
			\qquad\text{for all }v\in V.
                 			$$
            This property and the Cauchy inequality show, for any $v\in V$,
		$$
			|R(v)|\le\sum_{a\in\Vh}|R_a(v|_{\omega_a})|\le\sum_{a\in\Vh}\norm{R_a}_{D,a}|v|_{\mathcal A,\omega_a}
			\le N_{\rm ov}^{1/2}\Bigl(\sum_{a\in\Vh}\norm{R_a}_{D,a}^2\Bigr)^{1/2}|v|_{\mathcal A,\Omega},
	     		$$
               which implies the lower bound in the asserted chain of
               inequalities.

		The definition of $R_a$ in \eqref{def:corrected-residual} and Assumption~\ref{ass:correction}(ii)
                 prove the kernel compatibility 
		$$
		R_a(p)=R(\psi_ap)-(\rho_a,p)_{\omega_a}=0 \quad \text{ for all } p\in\ker_a.
		$$
		Given $v\in V_a$, choose the decomposition $v=v_0+p$ from Assumption~\ref{ass:partition}(ii) with $p\in \ker_a$ and $Dv_0=Dv$. The kernel compatibility implies $R_a(v)=R_a(v_0)$. 
               Since $\psi_av_0\in V$ with support in $\overline{\omega_a}$ 
                by Assumption~\ref{ass:partition}(i), the Cauchy inequality 
              gives 
           $|R(\psi_av_0)|\le|u-u_h|_{\mathcal A,\omega_a}|\psi_av_0|_{\mathcal A,\omega_a}$ 
           and the definition of $R_a$ in \eqref{def:corrected-residual} gives
		\begin{equation}
       \label{lem11}
		|R_a(v)| = |R_a(v_0)| \le
		|u-u_h|_{\mathcal A,\omega_a}|\psi_av_0|_{\mathcal A,\omega_a}
		+|(\rho_a,v_0)_{\omega_a}|.
		\end{equation}
		The spectral bounds \eqref{eq:mathcalA}, 
                the local stability in Assumption~\ref{ass:partition}(ii), and Assumption~\ref{ass:correction}(iii) show
		$$
			|\psi_av_0|_{\mathcal A,\omega_a}\le(\alpha^*)^{1/2}\norm{D(\psi_av_0)}_{\omega_a}
			\le(\alpha^*/\alpha_*)^{1/2}C_{\psi,P}|v|_{\mathcal A,\omega_a},
			$$
		and
		$$
			|(\rho_a,v_0)_{\omega_a}|\le\norm{\rho_a}_{\omega_a}\norm{v_0}_{\omega_a}
			\le\alpha_*^{-1/2}C_PC_\rho|u-u_h|_{\mathcal A,\omega_a}|v|_{\mathcal A,\omega_a}.
			$$
		The combination with \eqref{lem11} and the supremum over
		suitable $v\in V_a$ proves 
		\begin{equation}
         \label{eq:lem12}
        \norm{R_a}_{D,a}\le C_{\rm loc}|u-u_h|_{\mathcal A,\omega_a} \text{ with }  C_{\rm loc}:=(\alpha^*/\alpha_*)^{1/2}C_{\psi,P}+\alpha_*^{-1/2}C_PC_\rho.
		\end{equation}
	       Finally, \eqref{eq:lem12}, the bounded overlap, and \eqref{eq:residual-norm} show
		$$
			\sum_{a\in\Vh}\norm{R_a}_{D,a}^2\le C_{\rm loc}^2\sum_{a\in\Vh}|u-u_h|_{\mathcal A,\omega_a}^2
			\le N_{\rm ov}C_{\rm loc}^2\norm R_{V'}^2,
			$$
		which implies the upper bound in the asserted chain of
                inequalities.
	\end{proof}

	\subsection{Discrete stable lifting}\label{subsec:abstract-lifting}
	
To bound the local dual norm $\norm{R_a}_{D,a}$ by computable quantities, we first characterize $\norm{R_a}_{D,a}$ via a continuous local lifting using the Riesz representation theorem and then introduce a stable discrete lifting in broken polynomial spaces.

Let $\mathcal D'(\Omega;\Xsp)$ denote the space of distributions on $\Omega$, i.e., the dual of $C_0^\infty(\Omega;\Xsp)$.
	For $\tau\in L^2(\Omega;\Ysp)$, define the \emph{distributional adjoint} $D^*\tau\in\mathcal D'(\Omega;\Xsp)$ by $\langle D^*\tau,v\rangle=(\tau,Dv)_\Omega$ for all $v\in C_0^\infty(\Omega;\Xsp)$,
   and define the space
\begin{equation}
	\label{def:divDiv}
	H(D^*,\Omega;\Ysp):=\bigl\{\tau\in L^2(\Omega;\Ysp):D^*\tau\in L^2(\Omega;\Xsp)\bigr\}.
\end{equation}
  Since $C_0^\infty(\Omega;\Xsp)$ is dense in $V$, every $\tau\in H(D^*,\Omega;\Ysp)$ satisfies $(D^*\tau,v)_\Omega=(\tau,Dv)_\Omega$ for all $v\in V$,
	and no boundary conditions are required on $\tau$ because $V$ incorporates homogeneous essential boundary conditions on $\partial \Omega$.
   On each patch $\omega_a$, define the local adjoint $D_a^*:L^2(\omega_a;\Ysp)\to V_a'$ by
   $$
   	\langle D_a^*\tau,v\rangle:=(\tau,Dv)_{\omega_a}\qquad\text{for all }v\in V_a.
   	$$
   Thus, given a linear functional $\mathcal G \in V_a'$, 
   \begin{equation}
   \label{def:localdual}
   D_a^*\tau=\mathcal G \text{ in }  V_a' \quad \text{ if and only if }  \quad  (\tau,Dv)_{\omega_a}=\mathcal G(v)  \text{ for all } v\in V_a.
   \end{equation}
Since tests $v\in V_a$ are unconstrained on $\Gamma_a^0=\partial\omega_a\setminus\overline{\Gamma_a^D}$, \eqref{def:localdual} requires natural (dual) boundary conditions for $\tau$ on $\Gamma_a^0$.
   
   \begin{remark}\label{rem:laplace-dual}
   	For the Laplace equation as in Remark~\ref{rem:laplace}, we have $D^*=-\divv$ and $H(D^*,\Omega;\Ysp)=H(\divv,\Omega;\R^d)$ without boundary conditions on $\partial\Omega$. For any $a\in\Vh$, the local residual $R_a(v)=R(\psi_av)$ for all $v \in V_a=\{v\in H^1(\omega_a):v=0\text{ on }\Gamma_a^D\}$.
   	 Thus, if $\tau\in L^2(\omega_a;\R^d)$ satisfies $(\tau,\nabla v)_{\omega_a}=R_a(v)$ for all $v\in V_a$, then $\tau\cdot n=0$ on $\Gamma_a^0=\partial\omega_a\setminus\overline{\Gamma_a^D}$, where $n$ is the outward unit normal to $\partial\omega_a$.
   \end{remark}

    The following minimum-norm characterization follows
    from the Riesz representation theorem
    \cite[Theorem~4.1.2]{BoffiBrezziFortin2013},
    applied to the continuous extension of
    $Dv\mapsto R_a(v)$ to the $L^2$-closure of $D(V_a)$
    with the weighted inner product
    $(\mathcal A\cdot,\cdot)_{\omega_a}$.
    
   \begin{lemma}[continuous local lifting]\label{lem:continuous-lifting}
   	Under Assumptions~\ref{ass:partition}--\ref{ass:correction}, it holds that
   	$$
   		\norm{R_a}_{D,a}=\min\{\norm{\mathcal A^{-1/2}\tau}_{\omega_a}:\tau\in L^2(\omega_a;\Ysp),\ D_a^*\tau=R_a\text{ in }V_a'\},
   		$$
   	and the minimum is attained by a unique field $M_a\in L^2(\omega_a;\Ysp)$.
   \end{lemma}

 For this discrete lifting, we assume discrete data, that is,
 $\mathcal A|_T$ is constant on each element $T\in\Th$ and 
$f$ belongs to a piecewise polynomial space
   \begin{equation}
   	\label{ass:f}
   	f\in\mathcal Q_h:=\bigl\{g\in L^2(\Omega;\Xsp) \cap \ker^\perp :g|_T\in\mathcal Q_T\text{ for all }T\in\Th\bigr\},
   \end{equation}
with some space  $\mathcal Q_T\subset L^2(T;\Xsp)$ of polynomial
functions.
More general $f$ will lead to additional data oscillation terms
and are discussed
 in Section~\ref{subsec:projected-load}.
   	
   	\begin{assumption}[stable discrete lifting]\label{ass:lifting}
   		For every vertex $a\in\Vh$, there exists a finite-dimensional piecewise
   		polynomial space $\Sigma_a\subset L^2(\omega_a;\Ysp)$ on $\mathcal T_a$ such that
   		$$
   			\mathcal A_a:=\{\tau_h\in\Sigma_a:D_a^*\tau_h=R_a\text{ in }V_a'\}\ne\emptyset,
   			\quad
   			\min_{\tau_h\in\mathcal A_a}\norm{\mathcal A^{-1/2}\tau_h}_{\omega_a}\le C_{\rm st}\norm{R_a}_{D,a},
   			$$
   		with $C_{\rm st}$ independent of the mesh size (possibly depending on fixed polynomial degrees and $\alpha^*/\alpha_*$).
   	\end{assumption}

By Lemma~\ref{lem:continuous-lifting}, $\norm{R_a}_{D,a}=\norm{\mathcal A^{-1/2}M_a}_{\omega_a}$ is the continuous minimum norm for $R_a$, so Assumption~\ref{ass:lifting} compares the discrete minimum norm in $\mathcal A_a$ with the continuous minimum norm for the same residual. 
Strict convexity on the nonempty closed affine set $\mathcal A_a$ defines the unique local reconstruction
	\begin{equation}\label{eq:minimization}
		M_h^a:=\argmin_{\tau_h\in\mathcal A_a}
		\tfrac12\norm{\mathcal A^{-1/2}\tau_h}_{\omega_a}^2,
	\end{equation}	
which will enter the design of the global equilibrated field $M_h$.

   	\begin{remark}
No a priori interelement continuity or boundary conditions are required for functions in the 
space $\Sigma_a$; they are imposed by the dual constraint $(\tau_h,Dv)_{\omega_a}=R_a(v)$ for all $v\in V_a$.
	For the Laplace equation as in Remark~\ref{rem:laplace}, given any $a \in \Vh$, an element-wise integration by parts leads to 
	$$
	\begin{aligned}
		R_a(v) & = R(\psi_a v) = (f, \psi_a v)_{\Omega} - (\nabla u_h, \nabla(\psi_a v))_{\Omega}  \\
		& = \sum_{T \in \mathcal T_a} ( \psi_a (f + \Delta u_h), v)_{T} - \sum_{F \in \mathcal E_a^{\rm i}}( \psi_a \jump{\nabla u_h \cdot n_F}_F, v)_{F}\quad  \text{ for all } v \in V_a.
	\end{aligned}
	$$
	By~\eqref{eq:minimization}, the discrete lifting $M_h^a$ satisfies $D_a^*M_h^a=R_a$ in $V_a'$, which is equivalent to
	\begin{equation}\label{eq:local-laplace}
		\begin{aligned}
			-\divv M_h^a &= \psi_a(f+\Delta u_h) &&\text{on } T\in\mathcal T_a,\\
			\jump{M_h^a\cdot n_F}_F &= -\psi_a\jump{\nabla u_h\cdot n_F}_F &&\text{on } F\in\mathcal E_a^{\rm i},\\
			M_h^a\cdot n &= 0 &&\text{on } F\in\mathcal E_a^0,
		\end{aligned}
	\end{equation}
	where $n$ is the outward unit normal to $\partial\omega_a$.
	Readers can refer to \cite{BraessSchoeberl2008, BraessPillweinSchoeberl2009} for details.
\end{remark}

	\subsection{Equilibrated estimator}\label{subsec:abstract-estimator}
	
	Extending each discrete lifting $M_h^a$ by zero outside $\omega_a$, define the global equilibrated field 
	\begin{equation}
	\label{def:flux}
	M_h:=\mathcal A Du_h+\sum_{a\in\Vh}M_h^a,\,
	\end{equation}
	and the local and the global estimators
	\begin{equation}
	 \label{def:estimator}
	\eta_T:=\norm{\mathcal A^{-1/2}(M_h-\mathcal A Du_h)}_T,\, \qquad 
\eta:=\Bigl(\sum_{T\in\Th}\eta_T^2\Bigr)^{1/2}.
	\end{equation}
	Recall the definition of $H(D^*,\Omega;\Ysp)$ in \eqref{def:divDiv}.
	The main result of this section is the following.
	
\begin{theorem}[reliability and efficiency]\label{thm:abstract}
	Under the data assumption \eqref{ass:f} and Assumptions~\ref{ass:partition}--\ref{ass:lifting}, the reconstructed field satisfies $M_h\in H(D^*,\Omega;\Ysp)$ and $D^*M_h=f$ in $L^2(\Omega;\Xsp)$. Moreover, the estimator $\eta$ 
	is reliable with constant one 
	\begin{equation*}
		|u-u_h|_{\mathcal A,\Omega}\le\eta,
	\end{equation*}
	and locally and globally efficient in the sense that 
	\begin{equation*}
		\eta_T\le C_{\rm st}C_{\rm loc}\sum_{a\in\mathcal V(T)}|u-u_h|_{\mathcal A,\omega_a}
	\text{ for all }T\in\Th,
        \quad\text{and}\quad
        \eta\lesssim |u-u_h|_{\mathcal A,\Omega}
	\end{equation*}
	with the constants $C_{\rm loc}$ and $C_{\rm st}$ from
	Lemma~\ref{lem:correction} and Assumption~\ref{ass:lifting}.
\end{theorem}

	\begin{proof}
	Since every $v\in V$ satisfies that $v|_{\omega_a}\in V_a$,
       the definition of $M_h$ in~\eqref{def:flux}, the local dual constraints $(M_h^a,Dv)_{\omega_a}=R_a(v|_{\omega_a})$, and conservation from Lemma~\ref{lem:correction} give
		\[
		(M_h,Dv)_\Omega
		=(\mathcal A Du_h,Dv)_\Omega+\sum_aR_a(v|_{\omega_a})
		=(\mathcal A Du_h,Dv)_\Omega+R(v)=(f,v)_\Omega.
		\]
This implies $D^*M_h=f$ almost everywhere,
and thus $M_h\in H(D^*,\Omega;\Ysp)$.  
Upon choosing $v=u-u_h$ and 
subtracting~\eqref{eq:continuous}, we find
$$
  0
  = (M_h-\mathcal A Du,D(u-u_h))_\Omega
  = (\mathcal A^{-1}(M_h-\mathcal A Du),\mathcal A D(u-u_h))_\Omega
  . 
$$
Expanding 
$M_h-\mathcal A Du_h=(M_h-\mathcal A Du)+\mathcal A D(u-u_h)$ 
with the binomial identity
therefore proves the hypercircle equality
$$
\eta^2=|u-u_h|_{\mathcal A,\Omega}^2+\norm{\mathcal A^{-1/2}(M_h-\mathcal A Du)}_\Omega^2.
$$
This proves the asserted reliability.
For the proof of local efficiency
we note that, on each $T\in\Th$, the triangle inequality, 
Assumption~\ref{ass:lifting}, and Lemma~\ref{lem:correction} 
prove
$$
	\eta_T\le\sum_{a\in\mathcal V(T)}\norm{\mathcal A^{-1/2}M_h^a}_{\omega_a}
	\le C_{\rm st}\sum_{a\in\mathcal V(T)}\norm{R_a}_{D,a}
	\le C_{\rm st}C_{\rm loc}\sum_{a\in\mathcal V(T)}|u-u_h|_{\mathcal A,\omega_a}.
	$$
Thus, bounded patch overlap and Lemma~\ref{lem:correction}
immediately yield the global efficiency 
$\eta\le N_{\rm ov}C_{\rm st}C_{\rm loc}|u-u_h|_{\mathcal A,\Omega}$.
\end{proof}

\subsection{Data oscillation and conservative reduction}
\label{subsec:projected-load}

We now extend the framework to general right-hand sides
$f\in L^2(\Omega;\Xsp)\cap\ker^\perp$.
For each $T\in\Th$, we define the element kernel as 
 \begin{equation*}
 \ker_T:=\operatorname{ker}(D|_T)=\{p\in L^2(T;\Xsp):Dp=0\text{ in }\mathcal D'(T;\Ysp)\}
 \end{equation*}
and consider a discrete approximation
$f_h\in\mathcal Q_h$ from the discrete space defined in \eqref{ass:f} 
with the orthogonality
\begin{equation}\label{eq:fh_choice}
    (f-f_h,p)_T=0 \quad\text{for all } p\in\ker_T 
                 \text{ and all } T\in\Th.
\end{equation}
This is satisfied by the elementwise $L^2$ projection onto 
$\mathcal Q_T$ provided $\ker_T\subset\mathcal Q_T$.

We assume the exact solution $u\in V$ with respect to $f$
and the discrete solution $u_h\in V_h$ to \eqref{eq:discrete} 
with respect to $f_h\in\mathcal Q_h$.
We define the discrete-load residual 
$R_h(v):=(f_h,v)_\Omega-(\mathcal ADu_h,Dv)_\Omega$ 
and the corrected patch residual $R_a(v):=R_h(\psi_av)-(\rho_a,v)_{\omega_a}$.
The choice of the discrete right-hand side $f_h$ for $u_h$
ensures that $R_h$ vanishes on $V_h$ and on $\ker$. 
	 Assume that the element Poincar\'e inequality holds with
some constant $\kappa_T$
\begin{equation}\label{eq:cell-poincare}
	\inf_{q\in\ker_T}\norm{v-q}_T\le\kappa_Th_T^m|v|_{\mathcal A,T}\qquad\text{for all }v\in V.
\end{equation}
Define the oscillations
\[
\osc_T(f):=\kappa_Th_T^m\norm{f-f_h}_T,\enspace
\osc_a(f)^2:=\sum_{T\in\mathcal T_a}\osc_T(f)^2,\enspace
\osc(f)^2:=\sum_{T\in\Th}\osc_T(f)^2.
\]

\begin{theorem}[data oscillation]\label{lem:projected-load}
Let $f\in L^2(\Omega;\Xsp)\cap\ker^\perp$ and $f_h\in\mathcal Q_h$ 
satisfy \eqref{eq:fh_choice} and assume
\eqref{eq:cell-poincare} for every $T\in\Th$.
Let $u\in V$ solve  \eqref{eq:continuous} with right-hand side
$f$ and let $u_h\in V_h$ solve \eqref{eq:discrete} with
right-hand side $f_h$.
Suppose Assumption~\ref{ass:partition} holds, Assumption~\ref{ass:correction}(i)--(ii) hold for $R_h$, and Assumption~\ref{ass:lifting} holds for $R_a$.
	If, in addition, $h_a^m\norm{\rho_a}_{\omega_a}\lesssim |u-u_h|_{\mathcal A,\omega_a}+\osc_a(f)$
	holds, then $M_h\in H(D^*,\Omega;\Ysp)$ satisfies $D^*M_h=f_h$ 
        and $\eta$ is reliable up to data oscillation
	\begin{equation*}
	|u-u_h|_{\mathcal A,\Omega}\le\eta+\osc(f)
        .
	\end{equation*}
	Furthermore, it is locally and globally efficient in the sense that
	$$
	\eta_T\lesssim\sum_{a\in\mathcal V(T)}\bigl(|u-u_h|_{\mathcal A,\omega_a}+\osc_a(f)\bigr)\, \text{ for all } T \in \Th,\quad \eta \lesssim |u-u_h|_{\mathcal A,\Omega}+\osc(f).
	$$
	\end{theorem}
	\begin{proof}
    The proof of $(M_h,Dv)_\Omega=(f_h,v)_\Omega$ for all $v\in V$, $D^*M_h=f_h$, and $M_h\in H(D^*,\Omega;\Ysp)$ is the same as in Theorem \ref{thm:abstract}.
	The $L^2$ orthogonality \eqref{eq:fh_choice} and \eqref{eq:cell-poincare} give
	\begin{equation}
	\label{lem:13}
	|(f-f_h,v)_T|\le\osc_T(f)|v|_{\mathcal A,T}
\qquad\text{for all }v\in V \text{ and all }T\in\Th.
	\end{equation}
The choice $v=u-u_h$ in \eqref{eq:continuous} 
and $(M_h,Dv)_\Omega=(f_h,v)_\Omega$  yields
	\[
	\begin{aligned}
	|u-u_h|_{\mathcal A,\Omega}^2
	=(M_h-\mathcal A Du_h,D(u-u_h))_\Omega+(f-f_h,u-u_h)_\Omega,
	\end{aligned}
	\]
        which, together with \eqref{lem:13},  
        leads to the asserted reliability bound.
	
	For the proof of efficiency, let $v\in V_a$ and 
decompose $v=v_0+p$ with $p\in\ker_a$ and $Dv_0=Dv$ as in Assumption~\ref{ass:partition}(ii). Since $R_a(p)=0$ by Assumption~\ref{ass:correction}(ii), we obtain
	\[
	R_a(v)=R_a(v_0)=(\mathcal A D(u-u_h),D(\psi_av_0))_{\omega_a}-(f-f_h,\psi_av_0)_{\omega_a}-(\rho_a,v_0)_{\omega_a}.
	\]
	Since $\psi_av_0\in V$ by Assumption~\ref{ass:partition}(i), applying~\eqref{lem:13} on each $T\in\mathcal T_a$ and the Cauchy--Schwarz inequality bounds the middle term by $\osc_a(f)|\psi_av_0|_{\mathcal A,\omega_a}$, whence Assumption~\ref{ass:partition}(ii) and the stability hypothesis on $\rho_a$ yield $\norm{R_a}_{D,a}\lesssim |u-u_h|_{\mathcal A,\omega_a}+\osc_a(f)$.
The remaining steps are those of Theorem~\ref{thm:abstract}.
	\end{proof}

Since multiplication by $\psi_a$ raises the polynomial 
degree of the local residual data, projecting $R_a$ onto 
a lower-degree functional $R_a^r$ before solving the 
local minimization as in
\cite{%
BraessSchoeberl2008,BraessPillweinSchoeberl2009,
ErnVohralik2015,ErnSmearsVohralik2017} 
is desirable.
The proof of the following corollary follows directly 
from Theorems \ref{thm:abstract} and  
\ref{lem:projected-load}, and is omitted here.

	\begin{corollary}[conservative reduction]\label{lem:stress-reduction}
	Under the assumptions of Theorem~\ref{lem:projected-load} (without requiring Assumption~\ref{ass:lifting} for $R_a$), suppose reduced local functionals $R_a^r\in V_a'$ with $a\in\Vh$ satisfy
	\begin{equation*}
		R_a^r(p)=0\quad\text{for all }p\in\ker_a,\qquad
		\sum_{a\in\Vh}R_a^r(v|_{\omega_a})=R_h(v)\quad\text{for all }v\in V,
	\end{equation*}
	and $\norm{R_a^r}_{D,a}\lesssim\norm{R_a}_{D,a}$. 
Suppose Assumption~\ref{ass:lifting} holds for $(R_a^r,\Sigma_a^r)$ in 
a subspace $\Sigma_a^r\subseteq\Sigma_a$,
and define the corresponding liftings and estimators
 $M_h^{a,r}$,  $M_h^r$, $\eta^r$, $\eta_T^r$ 
by \eqref{eq:minimization}, \eqref{def:flux}, and \eqref{def:estimator}.
Then $M_h^r\in H(D^*,\Omega;\Ysp)$ satisfies $D^*M_h^r=f_h$, 
and $\eta^r$ is reliable and locally and globally efficient 
in the sense of Theorem~\ref{lem:projected-load}.
	\end{corollary}

\begin{remark}
\label{rem:laplace-reduction}
For the low-order discretization of the Laplacian
from Remark~\ref{rem:laplace}
choose $f_h$ as the piecewise constant $L^2$ projection of $f$.
Then $f-f_h$ has piecewise zero average
so that the Poincar\'e inequality
yields \eqref{eq:cell-poincare} with 
$\kappa_T=\pi^{-1}$.
Since both $f_h$ and $\jump{\nabla u_h\cdot n_F}_F$ are piecewise
constant and $\Delta u_h|_T=0$, the functions $\psi_af_h$ 
and $\psi_a\jump{\nabla u_h\cdot n_F}_F$ in \eqref{eq:local-laplace}
are piecewise affine and admit a stable lifting in 
$\Sigma_a=\mathrm{RT}_1(\mathcal T_a)$ (with $\rho_a=0$)
\cite{BraessPillweinSchoeberl2009,ErnVohralik2015,ErnSmearsVohralik2017}.
By projecting these quantities onto the piecewise constants 
with respect to the triangulation and the hyper-faces,
respectively,
we obtain a reduced residual $R_a^r$ that vanishes for
constants and sums up to $f_h$ and $\jump{\nabla u_h\cdot n_F}_F$
by the partition-of-unity property.
We can then apply the $\mathrm{RT}_0$ interpolant elementwise,
which conserves elementwise integral mean
of the divergence.
The resulting 
$\tau_h^r\in\Sigma_a^r=\mathrm{RT}_0(\mathcal T_a)$
is bounded in $L^2(\omega_a)$ by 
$\norm{R_a}_{\nabla,a}$
and, consequently,
$\norm{R_a^r}_{\nabla,a}\le\norm{\tau_h^r}_{\omega_a}\lesssim\norm{R_a}_{\nabla,a}$.
Thus,
Assumption~\ref{ass:lifting} holds for $(R_a^r,\Sigma_a^r)$ 
by \cite{BraessPillweinSchoeberl2009,ErnVohralik2015}.
\end{remark}

	\section{Finite-Dimensional Kernel: Biharmonic Operator}
	\label{sec:finite-dim}
	
In this section, we  construct the kernel-compatible correction $\rho_a$ 
and a stable discrete lifting for the quintic Argyris discretization 
of the biharmonic equation.
The extension to other problems with finite-dimensional kernel such as
linear elasticity is left as Remark~\ref{rem:elasticity}.

	\subsection{Settings}\label{subsec:biharmonic}

	Let $\Omega\subset\R^2$ be a connected and  open Lipschitz polygon
        with a mesh $\Th$ as in Section~\ref{sec:framework}.
        Assuming that $f$ is piecewise affine with respect to $\Th$, 
	we consider the clamped biharmonic problem 
	$\Delta^2 u = f$ in $\Omega$ with  $u = \partial_n u = 0$ on $\partial \Omega$,
        where $n$ is the outer unit normal to $\partial \Omega$. 
        In the setting of Section~\ref{sec:framework},
	$$
	\Xsp=\R, \quad  \Ysp=\Sym,  \quad V=H_0^2(\Omega), \quad  D=\Hess, \quad  \mathcal A=\mathcal I, \quad D^*=\divv\Div,
	$$ 
	where 
        $\mathcal I$ is the identity and $\Div$ is the row-wise divergence operator.
        For any suitable domain $G$, let $|v|_{2,G}:=\norm{\Hess v}_G$ denote
        the energy seminorm. 
The exact solution $u\in V$ satisfies $(\Hess u,\Hess v)_\Omega=(f,v)_\Omega$ for all $v\in V$.
	The quintic Argyris space \cite{Ciarlet2002} is defined as
	\[
		S_h=\{v_h\in C^1(\overline\Omega):{}v_h|_T\in\Pp5(T)
           \text{ for all }T\in\Th, \, \Hess v_h\text{ is single-valued at $a \in \Vh$}\}.
	\]
        Its subspace with boundary conditions is denoted by $V_h=S_h\cap V$.
      The discrete problem reads as: Find $u_h \in V_h$ such that 
    \begin{equation}
    \label{eq:discrete-bi}
		(\Hess u_h,\Hess v_h)_\Omega=(f,v_h)_\Omega \qquad \text{ for all }v_h\in V_h.
    \end{equation}
    The residual then takes the form
    $R(v) = (f, v)_{\Omega} - (\nabla^2 u_h, \nabla^2v)_\Omega$ for any $v \in V$,
    and we recall $|u-u_h|_{2,\Omega}=\| R \|_{V'}$.
	
The global residual $R \in V'$ can be viewed as a polynomial 
distributional functional \cite{BraessSchoeberl2008} in the following
sense.
Given any $\tau\in C^2(\bar T;\Sym)$ and $v\in H^2(T)$, it follows from  the element Green identity~\cite[Lemma 2.1]{CH2025} that  $ (\tr_T^{\dD} \tau, \tr_T^{\nabla^2} v)_{\partial T} = (\tau,\Hess v)_T- {}(\dD\tau,v)_T$, where 
	$$
	(\tr_T^{\dD} \tau, \tr_T^{\nabla^2} v)_{\partial T} =  \sum_{F\in \mathcal E(T)}\big((\tr_{T,F}^1\tau,\partial_{n_T}v)_F - (\tr_{T,F}^2\tau,v)_F\big)
	+\sum_{z\in\mathcal V(T)}\tr_{T}^z\tau\,v(z).
	$$
	Here $n_T$ and $t_T$ denote the unit outward normal and counterclockwise unit tangent vectors to an edge $F\in\mathcal E(T)$,  $\tr_{T,F}^1\tau:=n_T^\top\tau n_T$, $\tr_{T,F}^2\tau:=n_T\cdot\Div\tau+\partial_{t_T}(t_T^\top\tau n_T)$ and $\tr_T^z(\tau):=\sum_{F\in\mathcal E(T), z\in\mathcal V(F)}(\nu_{F,z}^\top\tau n_T)(z)$, where $\nu_{F,z}$ is the unit tangent vector along $F$ pointing outward at the endpoint $z$.
Utilizing this relation for $\tau = \nabla^2 u_h$ on each $T \in \Th$, noting that $u_h \in V_h \subset H_0^2(\Omega)$ has single-valued Hessian at vertices and continuous normal derivative across interior edges, 
one computes 
	\begin{equation}\label{app:global-data}
		R(v)=\sum_{T\in\Th}(r_T,v)_T-\sum_{F\in\Eh^{\rm i}}(r_F^1,\partial_{n_F}v)_F
		+\sum_{F\in\Eh^{\rm i}}(r_F^2,v)_F
		\qquad\text{for all }v\in V,
	\end{equation}
with the residuals
$r_T:=f-\Delta^2u_h|_T\in\Pp1(T)$, $r_F^1:=\jump{\tr_F^1(\Hess u_h)}_F=\jump{\partial_{n_Fn_F}u_h}_F\in\Pp3(F)$, and $r_F^2:=\jump{\tr_F^2(\Hess u_h)}_F=\jump{\partial_{n_F}\Delta u_h}_F\in\Pp2(F)$. All jumps use the fixed orientation of $F$ defined in Section~\ref{sec:meshes}.
	
Let $\psi_a\in S_h$ be the vertex-value basis function at $a$.
Its value at $a$ is one and all remaining Argyris degrees of freedom 
are zero.
Thus $\sum_a\psi_a=1$ and $\supp\psi_a\subset\overline{\omega_a}$. 
   Given $a \in \Vh$, it is easy to verify that $\partial_{n_F}\psi_a=0$ for all edges $F \in \Eh$ and $\psi_a=\nabla\psi_a=0\text{ on }\Gamma_a^0$.
	The local spaces and kernels are
	\[
	V_a=\{v\in H^2(\omega_a):v=\partial_nv=0\text{ on }\Gamma_a^D\},
	\quad
	\ker_a= \Pp1(\omega_a) \text{ for } a\in\Vh^{\rm i},
	\]
	and $\ker_a=\{0\}$ for $a\in\Vh^\partial$.
The usual almost-affine theory \cite{Ciarlet2002} implies
the scaling $h_a^j\norm{\nabla^j\psi_a}_{L^\infty(\omega_a)}\lesssim1$ ($0\le j\le2$).
	Moreover, the zero extension of $\psi_av$ belongs to $V$ for all $v\in V_a$ since $\psi_a=\nabla\psi_a=0$ on $\Gamma_a^0$.
 Subtracting a suitable affine function
 yields $v_0$ with 
$h_a^{-2}\norm{v_0}_{\omega_a}+h_a^{-1}\norm{\nabla v_0}_{\omega_a}\le C_P|v|_{2,\omega_a}$ and $|\psi_av_0|_{2,\omega_a}\le C_\psi(1+2C_P)|v|_{2,\omega_a}$.
	
	Since $\psi_ap$ can have degree six for $p\in\Pp1(\omega_a)$ and hence does not generally belong to $V_h$, the standard localization $\tilde R_a(v)=R(\psi_av)$ for all $v\in V_a$ does not satisfy  $\tilde R_a(p)=0$ by the usual Galerkin orthogonality. 
	By contrast, for any interior vertex $a\in\Vh^{\rm i}$, the inclusion $\psi_a\Pp1(\omega_a)\subset V_h$ holds for the Argyris spaces of degree at least six~\cite[Section 2.2]{DingLi2026}. 
We will now give the details of
the construction of the correction $\rho_a$.

		\subsection{Finite-dimensional kernel correction}\label{subsec:unified-fd}
		
We first localize the global residual~\eqref{app:global-data} to the elements
by splitting interior-edge contributions between its adjacent triangles,
	\begin{equation}\label{app:allocation}
		R_T(v):=(r_T,v)_T+
		\frac12\sum_{\substack{F\in \mathcal E(T) \cap \Eh^{\rm i}}}
		\bigl(-(r_F^1,\partial_{n_F}v)_F+(r_F^2,v)_F\bigr)
	\end{equation}
and thus $R(v)=\sum_T R_T(v|_T)$ for all $v\in V$. Let $\ker_T:=\Pp1(T)$ denote the local affine kernel on $T$ and let $I_T$ 
be the standard Argyris interpolant on $T$ and define
	\begin{equation}\label{eq:interp-defect}
		E_{T,a}(p):=\psi_a|_Tp-I_T(\psi_a|_Tp)
		\qquad \text{for all } p\in\ker_T.
	\end{equation}
	Define $\rho_{T,a}\in\ker_T$ by the symmetric positive-definite mass problem
	\begin{equation}\label{eq:correction}
		(\rho_{T,a},p)_T=R_T(E_{T,a}(p))
		\qquad\text{for all }p\in\ker_T,
	\end{equation}
	and let $\rho_a|_T=\rho_{T,a}$ for all $T \in \mathcal T_a$, extended by zero outside $\omega_a$.
	
	\begin{remark}[size of the element correction]\label{rem:system-size}
		Since $E_{T,a}(1)=0$, \eqref{eq:correction} gives $\int_T \rho_{T,a} =0$, which implies $\rho_{T,a}=c_{T,a}\cdot(x-x_T)$ with $x_T$ the centroid of $T$. By \eqref{eq:correction}, then 
		\[
		\Bigl(\int_T(x-x_T)(x-x_T)^\top\,dx\Bigr)c_{T,a}
		=\bigl(R_T(E_{T,a}(x_j-x_{T,j}))\bigr)_{j=1}^2.
		\]
		Thus, each correction  requires only a $2\times2$ system on each element for each vertex.
	\end{remark}

     In the following, we verify that $\rho_a$ satisfies  Assumption~\ref{ass:correction}.
     
     \begin{lemma}[elementwise kernel correction for Argyris]\label{prop:argyris-correction}
     	Let $f|_T\in\Pp1(T)$ for all $T\in\Th$. The piecewise affine densities $\rho_a\in\Pp1(\mathcal T_a)$ defined by~\eqref{eq:correction} satisfy Assumption~\ref{ass:correction}.
     \end{lemma}
     
    \begin{proof}
	  \emph{Assumption~\ref{ass:correction}(i)}.  
       Given any $T \in \Th$, it follows from \eqref{eq:correction},
       \eqref{eq:interp-defect}, the partition of unity property of the $\psi_a$
        and the projection property $I_Tp=p$ for $p\in\ker_T$ that
	  $$
	  	\Bigl(\sum_{a\in\mathcal V(T)}\rho_{T,a},p\Bigr)_T
	  	=R_T\Bigl(\sum_{a\in\mathcal V(T)}E_{T,a}(p)\Bigr)= R_T( p-I_Tp ) 
              = 0\quad\text{for all } p\in \ker_T.
	  	$$
  Thus, $\sum_{a\in  \Vh}\rho_{a}=0$ follows from $\sum_{a\in\mathcal V(T)}\rho_{T,a} \in \ker_T$ and $\rho_a|_T=\rho_{T,a}$ on $\mathcal T_a$, with zero extension outside $\omega_a$.

	\emph{Assumption~\ref{ass:correction}(ii)}.  
        Let $I_h$ denote the global counterpart of the 
         local interpolants, which maps sufficiently smooth functions
       to $V_h$.
       For an interior vertex $a$, 
       $I_h(\psi_ap)$ belongs to $V_h$ and is supported in $\overline{\omega_a}$. 
       Moreover, on the edge of $T$ opposite $a$, both $E_{T,a}(p)$ and its gradient vanish.  
       Given any $a \in \Vh^{\rm i}$ and $p\in\ker_a$, extending $\psi_ap$ by zero outside $\omega_a$ 
       thus gives $\psi_ap\in V$ and $\psi_ap-I_h(\psi_ap)\in V$.  
       Applying $R(v)=\sum_T R_T(v|_T)$,~\eqref{eq:correction}, and Galerkin orthogonality $R(I_h(\psi_ap))=0$ yields
		\[
		(\rho_a,p)_{\omega_a}
		=\sum_{T\in\mathcal T_a}R_T(E_{T,a}(p))
		=R\bigl(\psi_ap-I_h(\psi_ap)\bigr)=R(\psi_ap).
		\]
		For $a \in \Vh \setminus \Vh^{\rm i}$, $\ker_a=\{0\}$, this holds immediately.
		
		\emph{Assumption~\ref{ass:correction}(iii)}. 
               Scaling arguments with the shape regularity give
		\begin{equation}\label{app:defect-bound}
			\norm{E_{T,a}(p)}_T
			+h_T^{1/2}\norm{E_{T,a}(p)}_{\partial T}
			+h_T^{3/2}\norm{\nabla E_{T,a}(p)}_{\partial T}
			\lesssim\norm p_T \text{ for all } p \in \ker_T.
		\end{equation}
		Recall the classical efficiency estimate of the residual-based estimator
                \cite{Verfuerth2013}, which states
		\begin{equation}\label{app:bubble}
			\begin{aligned}
				h_T^2\norm{r_T}_T \lesssim |u-u_h|_{2,T},\quad
				h_F^{1/2}\norm{r_F^1}_F   + h_F^{3/2}\norm{r_F^2}_F \lesssim |u-u_h|_{2,\omega_F},
			\end{aligned}
		\end{equation}
		where $\omega_F$ consists of the two triangles adjacent to $F$. 
		Since the defect $E_{T,a}(p)$ and its gradient vanish on the edge opposite $a$, every nonzero edge contribution in $R_T(E_{T,a}(p))$ has $\omega_F\subset\omega_a$. The Cauchy--Schwarz inequality, ~\eqref{app:defect-bound}, and~\eqref{app:bubble} therefore give
		$h_T^2|R_T(E_{T,a}(p))|	\lesssim\norm p_T |u-u_h|_{2,\omega_a}$.
 Taking $p=\rho_{T,a} \in \ker_T$ in \eqref{eq:correction}
eventually yields
$h_a^2\norm{\rho_a}_{\omega_a}\lesssim |u-u_h|_{2,\omega_a}$.
This verifies Assumption~\ref{ass:correction}(iii).
		    \end{proof}
		
\subsection{Discrete lifting}\label{subsec:argyris-lifting}
Recall that $f$ is piecewise affine.
 Given
	$v\in V_a$, we substitute $\psi_av$ into~\eqref{app:global-data}. Since
	$\partial_{n_F}\psi_a=0$ on every edge, we have
	$\partial_{n_F}(\psi_av)=\psi_a\partial_{n_F}v$ along any edge.
	 This gives the corrected patch functional
	\begin{equation}\label{app:patch-data}
		R_a(v)=\sum_{T\in\mathcal T_a}(g_{T,a},v)_T
		+\sum_{F\in\mathcal E_a^{\rm i}}\bigl\{(g_{F,a}^1,\partial_{n_F}v)_F
		+(g_{F,a}^2,v)_F\bigr\}
		\quad \text{for all }v\in V_a,
	\end{equation}
	with polynomial quantities
	\begin{equation}\label{app:patch-coefficients}
		g_{T,a}=\psi_ar_T-\rho_{T,a}\in\Pp6(T),
		\, g_{F,a}^1=-\psi_ar_F^1\in\Pp8(F),
		\, g_{F,a}^2=\psi_ar_F^2\in\Pp7(F).
	\end{equation}
We choose the space $\Sigma_a:=\Pp8(\mathcal T_a;\Sym)$ and seek the 
discrete lifting $M_h^a\in\Sigma_a$ in~\eqref{eq:minimization} satisfying
\begin{equation}\label{app:local-minimization}
	(M_h^a,\Hess v)_{\omega_a}=R_a(v)\qquad\text{for all }v\in V_a.
\end{equation}

\begin{remark}
By the element Green identity, the dual constraint~\eqref{app:local-minimization} is equivalent to the element equations $\dD(M_h^a|_T)=g_{T,a}$ on $T\in\mathcal T_a$, the jump conditions $\jump{\tr_F^1 M_h^a}_F=g_{F,a}^1$ and $-\jump{\tr_F^2 M_h^a}_F=g_{F,a}^2$ on $F\in\mathcal E_a^{\rm i}$, the homogeneous outer-boundary traces $\tr_F^1 M_h^a=\tr_F^2 M_h^a=0$ on $F\subset\Gamma_a^0$, and the vertex 
conditions $\sum_{T\ni z}\tr_{T}^z(M_h^a|_T)=0$ for $z\in\mathcal V_a\setminus\overline{\Gamma_a^D}$, with no trace prescribed on $\Gamma_a^D$ where $v$ and $\partial_n v$ vanish.
These conditions lead to a finite-dimensional constrained quadratic problem.
\end{remark}
	
The discrete lifting result of~\cite[Theorem~A.1]{DingLi2026} 
(which applies to compatible functionals of the form~\eqref{app:patch-data} with coefficient degrees $(k-2,k,k-1)$) 
can be applied to $R_a$ in~\eqref{app:patch-data}--\eqref{app:patch-coefficients} with $k=8$.
It shows that $\mathcal A_a\ne\emptyset$ and that the minimum-norm solution $M_h^a\in\Pp8(\mathcal T_a;\Sym)$ of~\eqref{app:local-minimization} satisfies $\norm{M_h^a}_{\omega_a}\lesssim\norm{R_a}_{\Hess,a}$, 
which verifies Assumption~\ref{ass:lifting}.
Theorem~\ref{thm:abstract} then yields an equilibrated
field $M_h\in H(\dD,\Omega;\Sym)$ with $\dD M_h=f$, 
constant-free reliability, and standard efficiency.

	 For a general $f\in L^2(\Omega)$, 
let $f_h \in \Pp1(\Th)$ be its $L^2$ projection to piecewise affines.
 Let $u_h\in V_h$ solve~\eqref{eq:discrete-bi} with $f_h$ in place of $f$, and form $\rho_a$, $R_a$, and its coefficients $(g_{T,a},g_{F,a}^1,g_{F,a}^2)$ from $R_h(v):=(f_h,v)_\Omega-(\Hess u_h,\Hess v)_\Omega$ by~\eqref{eq:correction} and~\eqref{app:patch-data}--\eqref{app:patch-coefficients} with $r_T:=f_h-\Delta^2u_h|_T$. Define the reduced projection 
		\begin{equation}\label{app:projection}
		g_{T,a}^r:=\Pi_1^Tg_{T,a}\in\Pp1(T),\,
		g_{F,a}^{1,r}:=\Pi_3^Fg_{F,a}^1\in\Pp3(F),\,
		g_{F,a}^{2,r}:=\Pi_2^Fg_{F,a}^2\in\Pp2(F),
	\end{equation}
	for all $T \in \mathcal T_a$ and $F \in \mathcal E_a^{\rm i}$.
	Let $R_a^r\in V_a'$ be the functional obtained by substituting $(g_{T,a}^r,g_{F,a}^{1,r},g_{F,a}^{2,r})$ for $(g_{T,a},g_{F,a}^1,g_{F,a}^2)$ in~\eqref{app:patch-data}. 
We choose the space $\Sigma_a^r:=\Pp3(\mathcal T_a;\Sym)$ and seek the 
discrete lifting $M_h^{a,r} \in\Sigma_a^r$ in~\eqref{eq:minimization} satisfying
	\begin{equation}\label{app:local-minimization-red}
		(M_h^{a,r},\Hess v)_{\omega_a}=R_a^r(v)\qquad\text{for all }v\in V_a.
	\end{equation}
	Similarly, once kernel compatibility $R_a^r|_{\ker_a}=0$ is verified below, the discrete lifting result in~\cite[Theorem A.1]{DingLi2026} applies to $R_a^r$ with $k=3$, yielding $\norm{M_h^{a,r}}_{\omega_a}\lesssim\norm{R_a^r}_{\Hess,a}$ and verifying Assumption~\ref{ass:lifting} for $(R_a^r,\Sigma_a^r)$.
	We summarize the main result of this subsection in the following corollary.
	
	\begin{corollary}[reduced Argyris estimator for general loads]\label{app:argyris-thm}
		Let $f\in L^2(\Omega)$ and $f_h|_T:=\Pi_1^Tf$ on each $T\in\Th$,
		let $u\in H_0^2(\Omega)$ solve $(\Hess u,\Hess v)_\Omega=(f,v)_\Omega$ for all $v\in H_0^2(\Omega)$, and let $u_h\in V_h$ solve $(\Hess u_h,\Hess v_h)_\Omega=(f_h,v_h)_\Omega$ for all $v_h\in V_h$.
		Let $\rho_a\in\Pp1(\mathcal T_a)$ be defined by~\eqref{eq:correction} with $r_T=f_h-\Delta^2u_h|_T$, let $R_a^r\in V_a'$ be defined by~\eqref{app:patch-data} with the projected data~\eqref{app:projection}, and let $M_h^{a,r}\in\Pp3(\mathcal T_a;\Sym)$ satisfy \eqref{app:local-minimization-red} with minimum norm.
We define
		\[
		M_h^r:=\Hess u_h+\sum_{a\in\Vh}M_h^{a,r},\quad
		\eta_T^r:=\norm{M_h^r-\Hess u_h}_T,\quad
	 	\eta^r:=\Bigl(\sum_{T\in\Th}(\eta_T^r)^2\Bigr)^{1/2},
		\]
		and let $\osc_T(f):=\pi^{-2}h_T^2\norm{f-f_h}_T$, $\osc_a(f)^2:=\sum_{T\in\mathcal T_a}\osc_T(f)^2$, and $\osc(f)^2:=\sum_{T\in\Th}\osc_T(f)^2$.
	 Then $M_h^r\in H(\dD,\Omega;\Sym)$ satisfies $\dD M_h^r=f_h$, and the global and local error estimates hold:
		\begin{equation*}
			|u-u_h|_{2,\Omega}\le\eta^r+\osc(f),\,
                      \quad
			\eta_T^r\lesssim\sum_{a\in\mathcal V(T)}\bigl(|u-u_h|_{2,\omega_a}+\osc_a(f)\bigr) \text{ for all }T\in\Th,
		\end{equation*}
		together with $\eta^r\lesssim |u-u_h|_{2,\Omega}+\osc(f)$.
	\end{corollary}
	
	\begin{proof}
		We verify the assumptions in Theorem~\ref{lem:projected-load} and Corollary~\ref{lem:stress-reduction}. 
           The orthogonality relation for $f-f_h$ follows from the
           design of $f_h$, and \eqref{eq:cell-poincare} follows from the
           Poincar\'e inequality~\cite{PW1960} with $\kappa_T=\pi^{-2}$.
           Standard efficiency bounds \cite{Verfuerth2013} similar to \eqref{app:bubble}
           lead to $h_a^2\norm{\rho_a}_{\omega_a}\lesssim |u-u_h|_{2,\omega_a}+\osc_a(f)$. For every $p\in\ker_a$, the projectors in~\eqref{app:projection} preserve all pairings in~\eqref{app:patch-data}, thus $R_a^r(p)=R_a(p)=0$.
	Since $\Pi_1^T$, $\Pi_3^F$, and $\Pi_2^F$ are projections on
        the polynomial spaces of $r_T$, $r_F^1$, and $r_F^2$ in \eqref{app:global-data}, summing $R_a^r(v|_{\omega_a})$ over $a\in\Vh$ recovers $R_h(v)$ for all $v\in V$.
Define the norm of the corrected residual $R_a$ in \eqref{app:patch-data} as 
\[
\mathcal D_a(R_a)^2:=\sum_{T\in\mathcal T_a}h_T^4\norm{g_{T,a}}_T^2
+\sum_{F\in\mathcal E_a^{\rm i}}
\bigl(h_F\norm{g_{F,a}^1}_F^2+h_F^3\norm{g_{F,a}^2}_F^2\bigr).
\]
Since affine functions are in the kernel of $R_a$,
similar to standard reliability proofs we obtain
with trace and Poincar\'e inequalities 
that $\norm{R_a}_{\nabla^2, a}\lesssim\mathcal D_a(R_a)$.
Conversely, standard efficiency arguments with bubble functions
\cite{Verfuerth2013}
give
$\mathcal D_a(R_a)\lesssim\norm{R_a}_{\nabla^2,a}$.
The non-expansivity of the projectors in \eqref{app:projection} 
then yields
$\norm{R_a^r}_{\nabla^2,a}\lesssim\mathcal D_a(R_a^r) \le\mathcal D_a(R_a)\lesssim\norm{R_a}_{\nabla^2,a}$. Together with Assumption~\ref{ass:lifting} for $(R_a^r,\Sigma_a^r)$ in~\cite[Theorem~A.1]{DingLi2026} with $k=3$, Corollary~\ref{lem:stress-reduction} completes the proof.
	\end{proof}

\begin{remark}[strongly symmetric linear elasticity]\label{rem:elasticity}
	For clamped linear elasticity in $\Omega\subset\R^d$ ($d\in\{2,3\}$), we let $\Xsp=\R^d$, $\Ysp=\Sym$, $V=H_0^1(\Omega;\R^d)$, $D=\eps$ with symmetric gradient $\eps(v):=\tfrac12(\nabla v+\nabla v^\top)$, $D^*=-\Div$, and $\mathcal A=\mathbb C$, where $\mathbb C$ is a piecewise constant symmetric uniformly positive-definite elasticity tensor.
     The element kernel is the space of infinitesimal rigid motions $\ker_T=\RM(T)$,
	so $\ker_a=\RM(\omega_a)$ for $a\in\Vh^{\rm i}$ and $\ker_a=\{0\}$ for $a\in\Vh^\partial$. For the lowest-order conforming $\Pp1$ elasticity element, the product of a 
standard hat function and a rigid-motion function does not generally belong to $V_h$.
 Following the same elementwise correction procedure recovers kernel compatibility, and symmetric $H(\Div)$-conforming tensor spaces~\cite{Hu2015,HZ2015} provide the discrete lifting.
 Mixed boundary conditions can be treated analogously to ~\cite{DEV2016}.
 Alternative approaches for equilibrated constructions are documented
in, e.g., \cite{AR2011, Ainsworth2010, CottereauDiezHuerta2009, NicaiseWitowskiWohlmuth2008}.
	\end{remark}

\begin{figure}[tb]
	\centering
	\includegraphics[width=\textwidth]{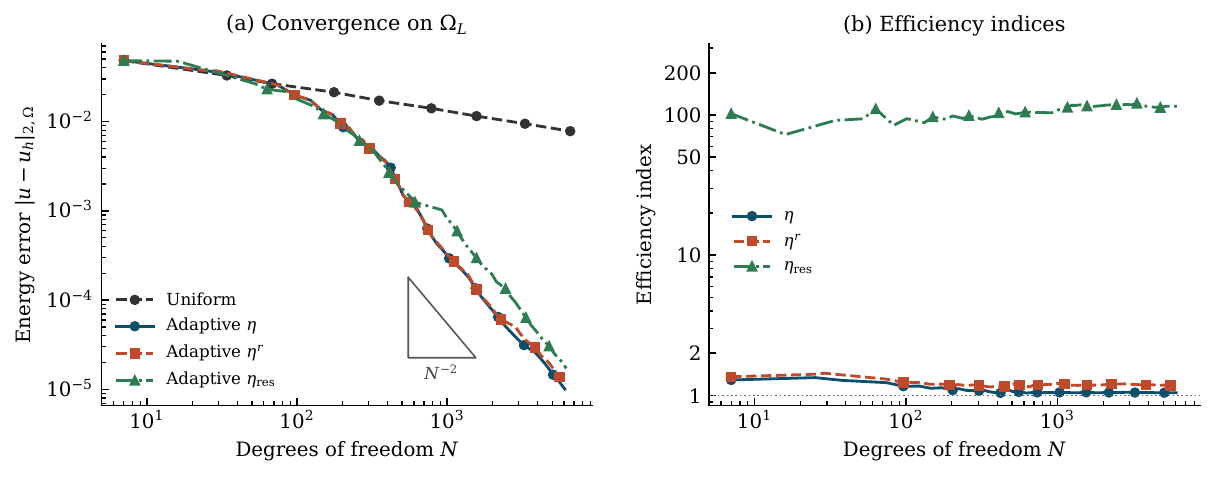}
	\caption{%
                 Convergence history (left) and efficiency indices (right)
                for the biharmonic problem of Example~\ref{ex:biharmonic}.
                }
	\label{fig:num-biharmonic}
\end{figure}

\begin{example}
\label{ex:biharmonic}
We consider the L-shaped domain $\Omega_L = (-1,1)^2 \setminus [0,1]^2$ and constant load $f=1$.
Recall the equilibrated estimators $\eta$ and the reduced $\eta^r$ constructed locally by $M_h^a \in \Pp8(\mathcal T_a; \mathbb{S})$ and $M_h^{a,r} \in \Pp3(\mathcal T_a; \mathbb{S})$, respectively.
For comparison, we recall the classical
residual-based estimator $\eta_{\rm res}$ from \cite{Verfuerth2013},
\[
\eta_{\mathrm{res},T}^2
:= h_T^4 \norm{r_T}_T^2
+ \sum_{F\in\mathcal E(T)\cap\Eh^{\rm i}}
\bigl(h_F \norm{r_F^1}_F^2 + h_F^3 \norm{r_F^2}_F^2\bigr).
\]
The  initial triangulation is obtained by dividing each unit square along the diagonal of slope $-1$. 
The discrete solutions and their error estimator terms are computed on a sequence of uniformly refined
meshes and on a sequence of meshes refined by an adaptive algorithm 
based on newest-vertex bisection and D\"orfler marking \cite{Verfuerth2013} 
with bulk parameter $\theta = 1/2$. 
By Galerkin orthogonality, the energy error is computed by 
$|u-u_h|_{2,\Omega}^2 = |u|_{2,\Omega}^2 - |u_h|_{2,\Omega}^2$, 
using the reference energy $|u|_{2,\Omega}^2 = 0.00357857007\dots$ 
computed with a $\Pp 8$ Argyris element on an adaptively refined mesh. For the quintic Argyris element, we run the adaptive algorithm separately with $\eta$, $\eta^r$, and $\eta_{\mathrm{res}}$ as refinement indicators.
Figure~\ref{fig:num-biharmonic} shows the convergence rates of these estimators and their efficiency indices. All the estimators recover optimal convergence rates, while equilibrated estimators obtain low efficiency indices.
\end{example}

	\section{Infinite-Dimensional Kernel: The Curl--Curl Problem}
	\label{sec:curlcurl}
	
Unlike the biharmonic problem, the curl-curl problem involves an infinite-dimensional local kernel.
We reduce the infinite‑dimensional kernel correction on vertex patches to 
a family of gradient-lifting problems on edge 
patches with finite-dimensional kernels.
	
	\subsection{Settings}\label{subsec:curl-setting}
	Let $\Omega\subset\R^3$ be a bounded, simply-connected Lipschitz 
        polyhedron with connected boundary and $\Th$ a mesh as in prior
        sections.
        We consider the problem $\curl \curl u=f$ in $\Omega$ with 
        $n\times u=0$ on $\partial\Omega$.
        In the notation of Section~\ref{sec:framework}, this corresponds
        to the choices
	$$
	\Xsp=\Ysp=\R^3,\quad D=D^*=\curl,\quad V=H_0(\curl;\Omega), \quad \mathcal A= \mathcal{I}, \quad \ker=\nabla H_0^1(\Omega). 
	$$
	Given $f\in L^2(\Omega;\mathbb R^3)\cap\ker^\perp$, the continuous problem seeks $u\in V \cap \ker^\perp$ such that
	\begin{equation}\label{curl:problem}
		(\curl u,\curl v)_\Omega=(f,v)_\Omega
		\qquad\text{for all }v\in V.
	\end{equation}
        Standard theory \cite{Monk2003} guarantees the well-posedness of~\eqref{curl:problem} on $V\cap\ker^\perp$.
        Recall the N\'ed\'elec space defined in Section~\ref{sec:meshes}.
	Let $V_h=\mathrm{ND}_k(\Th)\cap V$ and assume that
	\begin{equation} 
	\label{curl-load-space}
f\in\mathcal Q_h:=\bigl\{g\in\mathrm{RT}_{k-1}(\Th)\cap H(\divv;\Omega):\divv g=0\bigr\}.
	\end{equation}
    The discrete solution $u_h\in V_h$ is defined as the solution to
    $(\curl u_h,\curl v_h)_\Omega=(f,v_h)_\Omega$ for all $v_h\in V_h$.
    The global residual is $R(v)=(f,v)_\Omega-( \curl u_h,\curl v)_\Omega$ for all $v\in V$. An elementwise integration by parts gives
	$$
		R(v)=\sum_{T\in\Th}(r_T,v)_T
		+\sum_{F\in\Eh^{\rm i}}(r_F,v)_F
		\qquad\text{for all }v\in H_0^1(\Omega;\mathbb{R}^3),
	$$
	where $r_T=f|_T-\curl(\curl u_h|_T)$ and $r_F:=\jump{n_F\times\curl u_h}_F$.

       Let $\psi_a$ denote the scalar piecewise affine vertex hat function 
       related to $a \in \Vh$. We recall that its support is the closure
       of the vertex patch $\omega_a$. 
       The local test space is 
	$$
	V_a=\{v\in H(\curl;\omega_a):n\times v=0 \text{ on }\Gamma_a^D\} \quad  \text{ for all } a \in \Vh.
	$$
	Since $\Omega$ is a Lipschitz polyhedron, each vertex patch $\omega_a$ is star-shaped with respect to $a$ and 
hence simply-connected.
By definition of $\Gamma_a^D$, the boundary part $\Gamma_a^D$ is connected for all $a\in\Vh^\partial$. Thus, 
the local exactness with tangential trace prescribed on $\Gamma_a^D$ gives 
	\begin{equation}\label{curl:local-kernel}
		\ker_a=\nabla W_a \text{ with } W_a=\{q\in H^1(\omega_a):q=0\text{ on }\Gamma_a^D\} \text{ for all } a \in \Vh.
	\end{equation}

	Given $v\in V_a$, let $v_0$ be its $L^2$-orthogonal projection onto $(\nabla W_a)^\perp$. Local exactness and the scaled Poincar\'e inequality give the decomposition
	$v=v_0+\nabla q$ with $q\in W_a$ satisfying $h_a^{-1}\norm{v_0}_{\omega_a}\lesssim\norm{\curl v}_{\omega_a}$ and
	$\curl v_0=\curl v$. 
    The zero extension of $\psi_av$ belongs to $V$, and
	$\curl(\psi_av_0)=\psi_a\curl v+\nabla\psi_a\times v_0$.
	The properties of $\psi_a$ and the Poincar\'e estimate for $v_0$
	 therefore verify Assumption~\ref{ass:partition}.
	
Within the framework of Section~\ref{sec:framework}, we seek a local 
piecewise polynomial lifting $M_h^a\in\Sigma_a$ satisfying
    \begin{equation}
    \label{def:Mha-curl}
	(M_h^a,\operatorname{curl}v)_{\omega_a} =R_a(v) \qquad\text{ for all } v\in V_a,
	\end{equation}
    which requires $R_a(p)=0$ for all $p \in \ker_a = \nabla W_a$.  Since $\psi_a\nabla q\notin V_h$ for general $q\in W_a$, the localization $\tilde R_a(v)=R(\psi_av)$ 
violates the kernel compatibility. Assumption~\ref{ass:correction}(ii) directly requires a piecewise polynomial field $\rho_a$ on $\mathcal T_a$ satisfying
    \begin{equation}
    \label{def:rhoa-curl}
    (\rho_a,\nabla q)_{\omega_a} =R(\psi_a\nabla q)  \qquad \text{ for all }  q\in W_a.
    \end{equation}
    Define $R_a(v):=R(\psi_av)-(\rho_a,v)_{\omega_a}$ for all $v \in V_a$. 
Then $R_a(p)=0$ for all $p \in \ker_a$ since $\ker_a = \nabla W_a$. 
In contrast to the finite-dimensional element moment system~\eqref{eq:correction},
\eqref{def:rhoa-curl} is tested by elements from the infinite-dimensional 
gradient space $\nabla W_a$ and cannot be resolved by an elementwise linear system.
Below we show that edge-patch gradient liftings and
assembly with edge basis functions directly produce a conservative kernel 
correction $\rho_a$ satisfying Assumption~\ref{ass:correction}.
This embeds the equilibrated estimator for the curl-curl problem
in our framework of Section~\ref{sec:framework}.

\subsection{Finite-dimensional edge-patch correction}
Recall the exact sequence on a contractible interior patch $\omega_a$,
		$$
			0\longrightarrow\mathbb R
			\longrightarrow H^1(\omega_a)
			\xrightarrow{\nabla}H(\operatorname{curl};\omega_a) \xrightarrow{\operatorname{curl}}
			H(\operatorname{div};\omega_a);
       $$
       for a boundary patch, the same sequence holds with homogeneous traces on $\Gamma_a^D$ and with $\R$ replaced by $\{0\}$.
We shall make use of the complex and replace the infinite-dimensional kernel 
correction \eqref{def:rhoa-curl} by a family of lifting problems associated 
to the gradient operator, which has a finite-dimensional kernel.
We achieve this via a reduction on edge patches using N\'ed\'elec edge basis functions.
We use the following notation for edges and their patches.
For each vertex $a\in\Vh$ 
and any  neighbouring vertex $b\in\mathcal V_a^{\partial}$, define the edge patch
$\omega_{ab}=\omega_a\cap\omega_b$
with $\operatorname{diam}(\omega_{ab})\eqsim h_a$
and define
$\mathcal T_{ab}=\mathcal T_a\cap\mathcal T_b$.
	Let $\Gamma_{ab}^D$ consist of the boundary faces containing the edge 
        confined by $a$ and $b$,
       let $\Gamma_{ab}^0$ be the remaining boundary faces of the patch, and define
	$$
	W_{ab}=\{q\in H^1(\omega_{ab}):q=0\text{ on }\Gamma_{ab}^D\}.
	$$
	For an (oriented) edge $(a,b)$, the lowest-order edge basis function is
	\begin{equation}\label{curl:whitney}
		\psi_{ab}=\psi_a\nabla\psi_b-\psi_b\nabla\psi_a=-\psi_{ba} \in\mathrm{ND}_1(\Th)\cap H(\curl;\Omega),
		\quad
		\sum_{b\in\mathcal V_a^{\partial}}\psi_{ab}=-\nabla\psi_a.
	\end{equation}
	All patch-supported functions are identified with their zero extensions when the extension belongs to a global test space. 	
	For $q\in W_a$, $\psi_aq\in H_0^1(\Omega)$ and $q|_{\omega_{ab}}\in W_{ab}$. Moreover, $q\psi_{ab}\in V$ for any $q\in W_{ab}$: on a patch-boundary face not containing the edge, 
the basis function has zero tangential trace; on a face containing the edge, 
the trace of $q$ is zero.  Define the scalar edge-patch residual
    \begin{equation}
    \label{def:Rab}
	R_{ab}(q):=R(q\psi_{ab}) \qquad\text{  for all } q\in W_{ab}.
    \end{equation}	
As a consequence of orientation, we see $R_{ab}=-R_{ba}$.
	The following lemma establishes the connection between the vertex-patch kernel incompatibility and the edge-patch residuals.
	
	\begin{lemma}[reduction of kernel incompatibility]
	\label{lem:reduction-ker}
	For any $a\in\Vh$ and $q\in W_a$, 
$$
	R(\psi_a\nabla q)
		=\sum_{b\in\mathcal V_a^{\partial}}R_{ab}(q|_{\omega_{ab}}).
	$$
	\end{lemma}
	\begin{proof}
	For any $q\in W_a$, the zero extension of $\psi_aq$ belongs to 
        $H_0^1(\Omega)$. The global kernel compatibility 
        $R(\nabla(\psi_aq))=0$ and \eqref{curl:whitney}--\eqref{def:Rab} yield
	\[
	\begin{aligned}
		R(\psi_a\nabla q) &=R(\nabla(\psi_aq)-q\nabla\psi_a) =-R(q\nabla\psi_a) =\sum_{b\in\mathcal V_a^{\partial}}R(q\psi_{ab}) =\sum_{b\in\mathcal V_a^{\partial}}R_{ab}(q|_{\omega_{ab}}).
	\end{aligned}
	\]
		\end{proof}
		
Using the representation from
Lemma~\ref{lem:reduction-ker}, instead of directly imposing \eqref{def:rhoa-curl}, 
we seek, on each edge patch $\omega_{ab}$, a piecewise polynomial vector field $\eta_{ab}$ satisfying
   \begin{equation}
   \label{def:etaab-curl}
	(\eta_{ab},\nabla q)_{\omega_{ab}} =R_{ab}(q) \qquad \text{ for all } q\in W_{ab}.
   \end{equation}
	Once such edge liftings are available, the vertex correction is obtained by
   \begin{equation}
   	\label{def:rhoa-sum}
   \rho_a:=\sum_{b\in\mathcal V_a^{\partial}}\eta_{ab},
   \end{equation}
where $\eta_{ab}$ is extended by zero to a global vector field.

We verify the compatibility condition for the edge lifting~\eqref{def:etaab-curl}. 
The kernel of the gradient operator on $W_{ab}$ is given by 
$\mathcal N_{ab} :=\operatorname{ker}(\nabla|_{W_{ab}}) = \Pp0(\omega_{ab})$ if $\Gamma_{ab}^D=\emptyset$,
and $\mathcal N_{ab} =\{ 0\}$  if $\Gamma_{ab}^D\neq\emptyset$. For an interior edge, 
the function $\psi_{ab}$ belongs to the lowest-order N\'ed\'elec space with zero tangential trace on $\partial\Omega$ and hence to $V_h$. The Galerkin orthogonality therefore gives $R_{ab}(1)=R(\psi_{ab})=0$. For a boundary edge, the kernel is trivial. Consequently,
\begin{equation}\label{curl:edge-compatibility}
 R_{ab}(q)=0 \qquad\text{for all }q\in\mathcal N_{ab}.
\end{equation}
The product rule for the curl operator gives
\begin{equation}
\label{eq:Rab}
	R_{ab}(q)
	={}(f\cdot\psi_{ab}
	-\curl u_h \cdot\operatorname{curl}\psi_{ab},q)_{\omega_{ab}} -(\psi_{ab}\times \curl u_h,\nabla q)_{\omega_{ab}}.
\end{equation}
Since $f|_T,(\curl u_h)|_T\in\mathbb P_{k-1}(T;\mathbb R^3)$ and $\psi_{ab}|_T\in\mathbb P_1(T;\mathbb R^3)$, both coefficients in \eqref{eq:Rab} are piecewise polynomials of degree at most $k$.
Introduce the piecewise polynomial space
$\Sigma_{ab}:=\mathrm{RT}_k(\mathcal T_{ab})$ and the edge-patch gradient dual norm
\[
\norm{R_{ab}}_{\nabla,ab}:=\sup_{q\in W_{ab},\ \norm{\nabla q}_{\omega_{ab}}>0}\frac{|R_{ab}(q)|}{\norm{\nabla q}_{\omega_{ab}}}.
\]
By kernel compatibility~\eqref{curl:edge-compatibility}, the polynomial representation~\eqref{eq:Rab}, and the stable Raviart--Thomas lifting of \cite[Proposition~4.1]{CF2023}, there exists $\eta_{ab}\in\Sigma_{ab}$ satisfying~\eqref{def:etaab-curl} and
\begin{equation}\label{curl:edge-lifting-bound}
	\norm{\eta_{ab}}_{\omega_{ab}}\lesssim\norm{R_{ab}}_{\nabla,ab}.
\end{equation}
\begin{remark}[edge-patch lifting as a local gradient lifting]\label{rem:edge-lifting-local}
	Problem~\eqref{def:etaab-curl} is itself a local discrete lifting problem of the form in Section~\ref{subsec:abstract-lifting} for the gradient operator $D=\nabla$ on the edge patch $\omega_{ab}$ (cf.\ Remarks~\ref{rem:laplace-dual} and~\ref{rem:curl-shifted-liftings}). In particular, choosing $\eta_{ab}$ as the minimum-$L^2(\omega_{ab})$-norm solution of~\eqref{def:etaab-curl} in $\mathrm{RT}_k(\mathcal T_{ab})$ realizes~\eqref{curl:edge-lifting-bound}.
\end{remark}

For each edge with endpoints $a,b$, we choose a fixed
 orientation and compute the corresponding lifting $\eta_{ab}$.
We define
\begin{equation}\label{curl:edge-orientation}
  \eta_{ba}:=-\eta_{ab}
\end{equation}
and note that, since $R_{ba}=-R_{ab}$ by Lemma~\ref{lem:reduction-ker},
$\eta_{ba}$ satisfies~\eqref{def:etaab-curl} for the reverse orientation.
The following lemma  verifies the construction of $\rho_a$ in \eqref{def:rhoa-sum} 
satisfying Assumption~\ref{ass:correction} when $f\in\mathcal Q_h$ in~\eqref{curl-load-space}.

\begin{lemma}[edge-patch kernel correction for curl-curl]\label{lem:curl-correction}
	Let $f\in\mathcal{Q}_h$ in~\eqref{curl-load-space}. For each edge of $\Th$ with a chosen
	orientation $(a,b)$, let $\eta_{ab}\in\mathrm{RT}_k(\mathcal{T}_{ab})$
	satisfy~\eqref{def:etaab-curl} and~\eqref{curl:edge-lifting-bound}, and let $\eta_{ba}:=-\eta_{ab}$.
	Then the fields $\rho_a\in\mathrm{RT}_k(\mathcal{T}_a)$, $a\in\Vh$,
	defined by~\eqref{def:rhoa-sum} satisfy Assumption~\ref{ass:correction} with a constant $C_\rho$ that
	depends only on the shape regularity of $\Th$.
\end{lemma}

\begin{proof}
\emph{Assumption~\ref{ass:correction}(i)}. 
We sum $\rho_a$ from \eqref{def:rhoa-sum} over all vertices $a$.
Since for any edge the pair of endpoints $a$ and $b$ appears twice
in the sum, \eqref{curl:edge-orientation}
shows
	$$
	\sum_{a\in\Vh}\rho_a
	=\sum_{a\in\Vh}\sum_{b\in\mathcal V_a^{\partial}}\eta_{ab} = \sum_{ \text{edges }\{a,b\}\text{ of }\Th}  (\eta_{ab}+\eta_{ba})
	=0.
	$$
	
	\emph{Assumption~\ref{ass:correction}(ii).} For any $p\in\mathcal N_a$, there exists $q\in W_a$ such that $p=\nabla q$. Since $q|_{\omega_{ab}}\in W_{ab}$, the edge constraint~\eqref{def:etaab-curl} and Lemma~\ref{lem:reduction-ker} give
	\[
	\begin{aligned}
		(\rho_a,p)_{\omega_a} =\sum_{b\in\mathcal V_a^{\partial}}
		(\eta_{ab},\nabla q)_{\omega_{ab}} =\sum_{b\in\mathcal V_a^{\partial}}R_{ab}(q|_{\omega_{ab}}) =R(\psi_a\nabla q) =R(\psi_ap).
	\end{aligned}
	\]
	
	\emph{Assumption~\ref{ass:correction}(iii).}
Given $q\in W_{ab}$, let $q_0$ denote $q$ minus its mean value on $\omega_{ab}$ if $\Gamma_{ab}^D=\emptyset$, and set $q_0=q$ otherwise.
  The compatibility condition~\eqref{curl:edge-compatibility} and the residual identity
	\eqref{eq:global-residual}, which in this case reads 
	$R(v)=(\curl(u-u_h),\curl v)_\Omega$ for $v=q_0\psi_{ab}$, and the Cauchy inequality give
	\begin{equation}
	\label{eq:Rabcurl}
	|R_{ab}(q)| = |R(q_0\psi_{ab})|    \le \norm{\curl(u-u_h)}_{\omega_{ab}}\norm{\curl(q_0\psi_{ab})}_{\omega_{ab}}.
	\end{equation}
The Poincar\'e inequality and the scaling of $\psi_{ab}$ imply
	$$
	\norm{q_0}_{\omega_{ab}}\lesssim h_{a}\norm{\nabla q}_{\omega_{ab}}
	\quad\text{and}\quad
	\norm{\curl(q_0\psi_{ab})}_{\omega_{ab}}
	\lesssim h_{a}^{-1}\norm{\nabla q}_{\omega_{ab}}.
	$$    
	This, combined with~\eqref{eq:Rabcurl} and the bound \eqref{curl:edge-lifting-bound}, shows $h_{a}\norm{\eta_{ab}}_{\omega_{ab}}\lesssim \norm{\curl(u-u_h)}_{\omega_{ab}}$.
	Summing over $b$ and the bounded overlap give
	$h_a\norm{\rho_a}_{\omega_a}\lesssim \norm{\curl(u-u_h)}_{\omega_a}$.
\end{proof}

	\subsection{Discrete lifting}\label{subsec:curl-vertex}

We construct a stable discrete lifting of $R_a$ satisfying
Assumption~\ref{ass:lifting}. 
Expanding $R_a(v)=R(\psi_av)-(\rho_a,v)_{\omega_a}$ 
with  the product rule gives
	\begin{equation}\label{curl:corrected-vertex-residual}
		R_a(v) ={}(\psi_af+\nabla\psi_a\times \curl u_h-\rho_a,v)_{\omega_a} -(\psi_a\,\curl u_h,\operatorname{curl}v)_{\omega_a}.
	\end{equation}
Since $f|_T,(\curl u_h)|_T\in\Pp{k-1}(T;\R^3)$, 
$\psi_a|_T\in\Pp1(T)$, and $\rho_a\in\mathrm{RT}_k(\mathcal T_a)$, 
we have $\psi_af+\nabla\psi_a\times \curl u_h-\rho_a \in\mathrm{RT}_k(\mathcal T_a)$ 
and $\psi_a\,\curl u_h\in\Pp{k}(\mathcal T_a;\R^3)$.
	We choose $\Sigma_a:=\mathrm{ND}_{k+1}(\mathcal T_a)$.
The constrained curl lifting of \cite[Theorem~3.3]{CFV2026}, applied 
after the polynomial shift described in Remark~\ref{rem:curl-shifted-liftings}, gives a solution $M_h^a\in\Sigma_a$ of the vertex lifting equation~\eqref{def:Mha-curl} with
\begin{equation}\label{curl:vertex-lifting-bound}
  \norm{M_h^a}_{\omega_a}\lesssim\norm{R_a}_{\curl,a}.
\end{equation}
This verifies Assumption~\ref{ass:lifting}.

\begin{corollary}[equilibrated curl-curl estimator]\label{cor:curl-estimator}
Under the load assumption $f\in\mathcal Q_h$ in~\eqref{curl-load-space}, let $M_h^a\in\mathrm{ND}_{k+1}(\mathcal T_a)$ be the solution of~\eqref{def:Mha-curl} with minimum norm, and define $M_h:=\curl u_h+\sum_{a\in\Vh}M_h^a$, $\eta_T:=\norm{M_h-\curl u_h}_T$, and $\eta:=(\sum_{T\in\Th}\eta_T^2)^{1/2}$. Then $M_h\in H(\curl;\Omega)$ satisfies $\curl M_h=f$,
 and the estimator is reliable  and locally efficient:
\begin{equation}\label{curl:bounds}
\begin{aligned}
\norm{\curl(u-u_h)}_\Omega\le\eta,  \qquad \eta_T\lesssim\sum_{a\in\mathcal V(T)}\norm{\curl(u-u_h)}_{\omega_a}\quad\text{for all }T\in\Th
.
\end{aligned}
\end{equation}
\end{corollary}
\begin{proof}
Assumptions~\ref{ass:partition}--\ref{ass:lifting} have been verified.
By strict convexity, there exists a uniquene of $M_h^a$,
and Theorem~\ref{thm:abstract} directly implies the assertion.
\end{proof}

\begin{remark}[relation to stable polynomial liftings]\label{rem:curl-shifted-liftings}
Up to a polynomial shift,
the presented construction is equivalent to the conforming reconstruction 
problems studied in~\cite{CF2023,CFV2026}.
To see this, we write the  residual \eqref{eq:Rab} 
as $R_{ab}(q)=(r,q)_{\omega_{ab}}-(g,\nabla q)_{\omega_{ab}}$ with $r = f\cdot\psi_{ab}
-\curl u_h \cdot\operatorname{curl}\psi_{ab}$ and $g = \psi_{ab}\times \curl u_h$.
Then, the constraint \eqref{def:etaab-curl} is equivalent to 
finding $\eta_{ab}+g\in H(\operatorname{div};\omega_{ab})$ such that 
$$
	-\operatorname{div}(\eta_{ab}+g)=r,\qquad 
	(\eta_{ab}+g)\cdot n=0
	\quad\text{on }\Gamma_{ab}^0.$$
The required condition $(r,1)_{\omega_{ab}}=0$ for $\Gamma_{ab}^D = \emptyset $ follows from ~\eqref{curl:edge-compatibility}.
 The discrete comparison~\cite[Proposition~4.1]{CF2023} and the 
minimum-norm characterization in Lemma~\ref{lem:continuous-lifting}, applied to the gradient, yield the 
estimate~\eqref{curl:edge-lifting-bound}.
Similarly, writing the corrected residual \eqref{curl:corrected-vertex-residual}
 as $R_a(v)=(j,v)_{\omega_a} -(\psi_a\,\curl u_h,\operatorname{curl}v)_{\omega_a}$,
the kernel compatibility $R_a|_{\mathcal N_a}=0$ implies
$(j,\nabla q)_{\omega_a}=0$ for all $q\in W_a$,
and hence
$\operatorname{div}j=0$ and  $j\cdot n|_{\Gamma_a^0}=0$.
Problem \eqref{def:Mha-curl} is therefore equivalent to finding 
$M_h^a+\psi_a\,\curl u_h\in H(\operatorname{curl};\omega_a)$ such that 
$$\operatorname{curl}(M_h^a+\psi_a\,\curl u_h)=j,\qquad 
	n\times(M_h^a+\psi_a\,\curl u_h)=0
	\quad\text{on }\Gamma_a^0.$$
The result of \cite[Theorem~3.3]{CFV2026} and
the minimum-norm continuous lifting characterization in
 Lemma~\ref{lem:continuous-lifting} then show \eqref{curl:vertex-lifting-bound}.
We remark that
both results provide stability constants which are
independent of the polynomial degree.
 The equivalence between conforming reconstructions and broken polynomial extensions is also discussed in~\cite[Remark~3.7]{CFV2026}.
\end{remark}

\begin{figure}[tb]
	\centering
	\includegraphics[width=\textwidth]{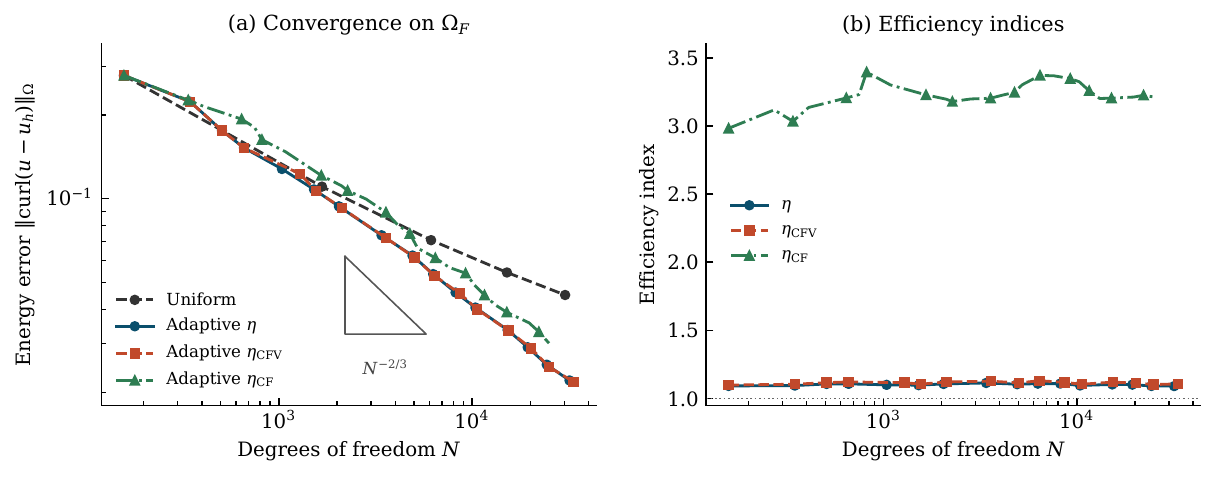}
	\caption{Convergence history (left) and efficiency indices (right)
		for the curl-curl problem of Example~\ref{ex:curl-curl}.}
	\label{fig:num-curlcurl}
\end{figure}

\begin{example}
\label{ex:curl-curl}
We consider the Fichera domain $\Omega_F = (-1,1)^3 \setminus [0,1]^3$ and constant divergence-free load $f = (1,1,0)$. 
The discrete method uses the space $V_h = \mathrm{ND}_2(\Th)\cap H_0(\curl;\Omega_F)$. Let $\eta$ be the equilibrated estimator in Corollary~\ref{cor:curl-estimator} obtained by
$\mathrm{RT}_2$ kernel correction in an edge-patch and the $\mathrm{ND}_3$ curl lifting in a vertex-patch.
Additionally, let $\eta_{\mathrm{CFV}}$ denote the equilibrated estimator in ~\cite{CFV2023} with a $\mathrm{ND}_3$ curl lifting in a vertex-patch, and let $\eta_{\mathrm{CF}}$ denote the equilibrated estimator in~\cite{CF2023} with a $\mathrm{RT}_2$ lifting in an edge-patch. 
The reliability bound of~\cite{CF2023} reads $\norm{\curl(u-u_h)}_{\Omega_F} \le C_L \eta_{\mathrm{CF}}$, where $C_L = 1$ is known for convex domains and remains unknown on the nonconvex domain $\Omega_F$; following~\cite[Section~6.4]{CF2023}, we plot $\eta_{\mathrm{CF}}$ with $C_L = 1$.
By contrast, both $\eta$ and $\eta_{\mathrm{CFV}}$ are constructed by equilibrated flux and therefore provide guaranteed upper bounds with constant one. The initial triangulation is obtained by subdividing each of the seven unit cubes of $\Omega_F$ into six tetrahedra. The refinement is based on longest-edge bisection with D\"orfler marking with bulk parameter $\theta = 0.5$ for $\eta$ and $\eta_{\mathrm{CFV}}$ and $\theta = 0.1$ for $\eta_{\mathrm{CF}}$. Note that all tetrahedra incident to the marked edges by $\eta_{\mathrm{CF}}$ will be refined. 
By Galerkin orthogonality, $\norm{\curl(u-u_h)}_{\Omega_F}^2 = \norm{\curl u}_{\Omega_F}^2 - \norm{\curl u_h}_{\Omega_F}^2$, where the reference energy $\norm{\curl u}_{\Omega_F}^2 = 1.913582...$ is used.

Figure~\ref{fig:num-curlcurl} shows the convergence rates of these estimators and their efficiency indices.
While uniform refinement suffers from the reentrant corner and edge singularities of $\Omega_F$, all three adaptive strategies obtain the optimal convergence rate slightly lower than $-2/3$, which is expected on isotropic meshes~\cite{Apel1999}.
Adaptive refinement driven by $\eta$ and $\eta_{\mathrm{CFV}}$ yields nearly identical errors and achieves lower efficiency indices compared with the edge-based strategy of $\eta_{\mathrm{CF}}$.
\end{example}

	\bibliographystyle{amsplain}
	\bibliography{references-hyperH2}
\end{document}